\documentclass[12pt,a4paper,reqno]{amsart} 
\usepackage[utf8]{inputenc} 
\usepackage[top=3cm, bottom=3.5cm, left=2.5cm, right=2.5cm]{geometry}
\usepackage{amsmath,amsthm,amsfonts,amstext,amssymb}
\usepackage{mathrsfs}
\usepackage{enumerate}
\usepackage{hyperref}
\usepackage{dsfont}
\usepackage{color}
\usepackage{centernot}
\usepackage{graphicx}
\usepackage{xcolor}
\hypersetup{
    colorlinks,
    linkcolor={blue!50!black},
    citecolor={blue!50!black},
    urlcolor={blue!80!black}
}

\usepackage{etoolbox}
\patchcmd{\section}{\scshape}{\bfseries\large}{}{}
\patchcmd{\subsubsection}{\itshape}{}{}{}
\makeatletter
\def\@seccntformat#1{\csname the#1\endcsname.\space}
\makeatother

\newtheorem{theorem}{Theorem}[section]
\newtheorem{corollary}[theorem]{Corollary}
\newtheorem{lemma}[theorem]{Lemma}
\newtheorem{proposition}[theorem]{Proposition}

\theoremstyle{definition}

\newtheorem{remark}[theorem]{Remark}

\numberwithin{equation}{section}

\usepackage{booktabs}
\usepackage{mathtools}
\newcommand{\E}{\mathbb{E}}
\newcommand{\N}{\mathbb{N}}
\renewcommand{\P}{\mathbb{P}}
\newcommand{\Q}{\mathbb{Q}}
\newcommand{\R}{\mathbb{R}}
\newcommand{\Z}{\mathbb{Z}}

\title{Loop percolation on the complete graph: 5 killing regimes}
\author[L. Makowiec]{Luca Makowiec}
\address{University of Leipzig\\
Department of Mathematics\\
Augustusplatz 10, 04109 Leipzig, Germany.}
\email{luca.makowiec@uni-leipzig.de}

\author[A. Sapozhnikov]{Artem Sapozhnikov}
\address{University of Leipzig\\
Department of Mathematics\\
Augustusplatz 10, 04109 Leipzig, Germany.}
\email{artem.sapozhnikov@math.uni-leipzig.de}

\date{\today}


\begin{document}

\begin{abstract}
We consider percolation on the complete graph $K_n$ induced by the Poisson ensemble of loops with killing parameter $\kappa_{n,\beta,\gamma}=\beta/(n-1)^\gamma$. 
For any values of the parameters, we determine the joint limiting distribution of the ordered component sizes. The connectivity structure exhibits five qualitatively different (and universal) behaviors with respect to the value of $\gamma$: $0<\gamma<1/2$, $\gamma=1/2$, $1/2<\gamma<1$, $\gamma=1$, $\gamma>1$. The limiting sizes of the components are given in terms of the scaling limit of the point process of loop lengths. 
\end{abstract}

\maketitle

\section{Introduction and main results}

The Erd\H{o}s--R\'{e}nyi random graph $G(n,p)$ serves as the canonical benchmark for phase transitions in random structures \cite{JLR00}. At the scale $p = \lambda/n$, the emergence of a giant component occurs as $\lambda$ passes through $1$: Below the critical value, all components are of size $O(\log n)$, while above it there is a unique giant component of linear size and all other components are of size $O(\log n)$. At criticality, there is a diverging number of mesoscopic components of order $n^{2/3}$, and their rescaled sizes converge in distribution (see \cite{Ald97}). At the denser scale $p = \lambda \log n/n$, a second transition takes place as $\lambda$ passes through $1$, marking the onset of full connectivity. 
In this paper, we study a percolation model on the complete graph governed by a positive parameter $\gamma$ that undergoes a double phase transition at $\gamma=1/2$ and $\gamma=1$. Aside from the fully connected regime for $\gamma>1$, the model differs qualitatively from $G(n,p)$ across all other regimes: for $0<\gamma\leq 1/2$, the graph exhibits a diverging number of mesoscopic components of order $n^\gamma$, whereas for $1/2<\gamma\leq 1$, a unique dominant component of order $n^\gamma$ emerges alongside a diverging number of secondary components of size $O(n^{1-\gamma})$.

\smallskip

Let $K_n$ be the complete graph on $[n] = \{1,\ldots,n\}$, without self-loops.
A (non-trivial) \emph{based loop} on $K_n$ is a sequence of vertices $\Dot{\ell} = (v_1, \ldots, v_m)$ with $m\geq2$, $v_i\neq v_{i+1}$ for $1\leq i<m$, and $v_m\neq v_1$.
The equivalence classes of based loops modulo cyclic shifts of their vertices are called \emph{loops}. 
Let $\alpha, \beta, \gamma>0$. For 
\[
\kappa =\kappa_{n,\beta,\gamma} = \frac{\beta}{(n-1)^{\gamma}},
\]
consider the measure $\Dot{\mu}_{n,\beta,\gamma}(\cdot)$ on the space of based loops that gives weight 
\[
\Dot{\mu}_{n,\beta,\gamma}(\Dot{\ell}) = \frac{1}{m}\Big(\frac{1}{1+\kappa}\Big)^m\Big(\frac{1}{n-1}\Big)^m
\]
to each based loop $\Dot{\ell} = (v_1, \ldots, v_m)$, and denote by $\mu_{n,\beta,\gamma}$ the pushforward of $\Dot{\mu}_{n,\beta,\gamma}$ on equivalence classes of based loops modulo cyclic shifts of their vertices. 
We are interested in the Poisson ensembles of loops $\mathcal{L} = \mathcal{L}_{n,\alpha,\beta,\gamma}$ with intensity $\alpha\mu_{n,\beta,\gamma}$, 
where $\alpha$ governs the amount of loops entering the picture, and $\kappa$ plays the role of killing on vertices penalizing appearance of large loops. 

\smallskip

The loop ensemble $\mathcal L$ induces a random subgraph of $K_n$: Two vertices $x,y\in [n]$ belong to the same connected component if there exist loops $\ell_1,\ldots, \ell_m\in\mathcal L$ such that $x$ is a vertex of $\ell_1$, $y$ is a vertex of $\ell_m$ and any pair of consecutive loops have a vertex in common. 
The first study of loop clusters on general graphs was done by Le Jan and Lemaire~\cite{LJL13}. On the complete graph, the model was studied by Chang \cite{Cha15} and Le Jan~\cite{LeJan25}. A systematic study of loop clusters on $\Z^d$ and the $d$-regular tree was done in \cite{CS16} and \cite{MS26}, see also \cite{Cha17, Vog26, Vog26new, BDKM26}. We refer the reader to \cite{CS16} and \cite[Section~1.2]{MS26} for a more detailed literature review.

\smallskip

In the setting of this paper, Chang~\cite{Cha15} proved that the mean total number of loops in $\mathcal L$ is asymptotic to $\alpha\gamma\log n$ and the length of a typical loop is $n^{U+o(1)}$, where $U$ is uniformly distributed on $(0,\gamma)$. He also showed that for $\gamma>1$, there exists a loop containing all the vertices of $K_n$ with probability tending to one. 
The case $\gamma=1$ was recently studied by Le Jan~\cite{LeJan25}. He identified the stochastic limits for the proportion of isolated vertices and for the number of connected components of each fixed size, and proved that for every $\varepsilon>0$, a connected component of size at least $n^{1-\varepsilon}$ exists with probability tending to one. 

\smallskip

In this paper, we develop a systematic study of the random graph of $K_n$ induced by $\mathcal L$ for $\gamma\in(0,1]$, motivated by some open problems in \cite{LeJan25}. We denote by $\mathcal I_n$ the set of isolated vertices in this graph, and by $\mathcal C_{n,1},\mathcal C_{n,2},\ldots$ the connected components of size at least $2$ listed in decreasing order of size (with ties broken arbitrarily and $\mathcal C_{n,k}=\varnothing$ if the number of components is smaller than $k$). Our main results imply that the connectivity structure exhibits five qualitatively different (and universal) behaviors with respect to the value of $\gamma$:
\begin{itemize}\itemsep4pt
\item 
If $\gamma > 1$, a loop covers the whole graph with probability tending to one, thus $\mathcal C_{n,1}=[n]$ with high probability, see \cite[Corollary~1.3]{Cha15}. 
\item 
If $\gamma=1$, the largest component $\mathcal C_{n,1}$ has a non-trivial random density, and the sizes of the remaining connected components of size at least $2$ converge in distribution.
\item 
If $\gamma\in(1/2,1)$, $|\mathcal C_{n,1}|/n^\gamma$ and $|\mathcal C_{n,k}|/n^{1-\gamma}$, for $k\geq 2$, converge to non-trivial random limits, and all loops with length of order $n^\gamma$ belong to $\mathcal C_{n,1}$ with high probability. 
\item 
If $\gamma=1/2$, $|\mathcal C_{n,k}|/\sqrt n$, for $k\geq 1$, converge to non-trivial random limits, and each $\mathcal C_{n,k}$ contains loops with length of order $\sqrt n$, more than one with positive probability.
\item 
If $\gamma\in(0,1/2)$, $|\mathcal C_{n,k}|/n^\gamma$, for $k\geq 1$, converge to non-trivial random limits, and each $\mathcal C_{n,k}$ consists of precisely one (simple) loop with high probability. 
\end{itemize}
A common ingredient in all regimes is the convergence of the point process of the rescaled loop lengths to an explicit Poisson point process on $(0,\infty)$; see Theorem~\ref{T:PPP_converge}. The limiting sizes of the components are given in terms of this Poisson point process.

\medskip 

We now state our main results precisely. Fix $\alpha,\beta>0$.
Let $\Xi_{\alpha, \beta}$ be a Poisson point process on $(0,\infty)$ with intensity measure 
\[
\alpha \frac{e^{-\beta x}}{x}dx. 
\]
We denote by $X_1>X_2>\ldots$ the atoms of $\Xi_{\alpha, \beta}$ in decreasing size and set 
\[
T_{\alpha,\beta}=\sum_{i\geq1}X_i.
\]
The random variable $T_{\alpha,\beta}$ has $\operatorname{Gamma}(\alpha,\beta)$ distribution, see Remark~\ref{rem:T-alpha-beta-law}.

\begin{theorem}\label{T:PPP_converge}
For any $\gamma>0$, 
\begin{equation*}
\Big(\sum_{\ell\in\mathcal{L}}\delta_{|\ell|/n^\gamma}, \frac{1}{n^\gamma}\sum_{\ell\in\mathcal{L}}|\ell|\Big) \xrightarrow[n\to\infty]{\mathrm{d}} \big(\Xi_{\alpha,\beta}, T_{\alpha, \beta} \big)
\end{equation*}
in the product of the space of locally finite point measures on $(0,\infty)$, equipped with the vague topology, and $\R$ with its usual topology. 

Furthermore, writing $L_{\max}$ for the length of the longest loop in $\mathcal L$, 
\begin{equation}\label{eq:longest_loop}
    \P\Big[\frac{L_{\max}}{n^\gamma}\leq t\Big]\longrightarrow \exp\Big( -\alpha\int_t^\infty\frac{e^{-\beta x}}{x}\,dx\Big),\quad t>0.
\end{equation}
\end{theorem}

\smallskip

Next, we obtain the joint scaling limit of component sizes in terms of $\Xi_{\alpha,\beta}$ and $T_{\alpha,\beta}$. The scaling limits are different in different regimes of $\gamma$, but otherwise only depend on $\alpha$ and $\beta$; in particular, they are universal for $\gamma\in(\frac12,1)$ resp.\ $\gamma\in(0,\frac12)$. 

\subsection*{Case \texorpdfstring{$\gamma=1$}{gamma=1}.} 
Let
\begin{equation}\label{eq:R_def}
    R_{\alpha,\beta}=e^{-T_{\alpha,\beta}},
\end{equation}
and, conditionally on $R_{\alpha,\beta}$, consider independent Poisson random variables 
\begin{equation} \label{def:N_d}
N_{\alpha,\beta,d} \sim \operatorname{Poisson}\Big(\alpha\frac{R_{\alpha,\beta}^d}{d}\Big), \quad d\geq 2.
\end{equation}
Since $\E[N_{\alpha,\beta,d}] = \frac{\alpha}d\E[R_{\alpha,\beta}^d] = \frac{\alpha}d\big(\frac{\beta}{\beta+d}\big)^\alpha$, all but finitely many of $N_{\alpha,\beta,d}$ are equal to $0$, almost surely, and we can define the sequence 
\[
M_{\alpha,\beta,2}, M_{\alpha,\beta,3},\ldots\in \{0\}\cup\{2,3,\ldots\},
\]
with (a) $M_{\alpha,\beta,k}\geq M_{\alpha,\beta,k+1}$ for all $k$ and (b) $|\{k: M_{\alpha,\beta,k} = d\}| = N_{\alpha,\beta,d}$ for all $d\geq 2$.

\begin{theorem}\label{thm:main-gamma-1}
Let $\gamma=1$. Then 
\begin{equation}\label{eq:main-gamma-1}
\Big(\frac{|\mathcal I_n|}{n}, \frac{|\mathcal C_{n,1}|}n, \big(|\mathcal C_{n,k}|\big)_{k\geq 2}\Big) \xrightarrow[n\to\infty]{\mathrm{d}}\Big(R_{\alpha,\beta}, 1 - R_{\alpha,\beta}, \big(M_{\alpha,\beta,k}\big)_{k\geq 2}\Big)
\end{equation}
with respect to the supremum topology. 
\end{theorem}
Le Jan \cite{LeJan25} proved that $|\mathcal I_n|/n\xrightarrow{\mathrm d}R_{\alpha,\beta}$ and that for any $d\geq 2$, the number of connected components of size $d$ converges in distribution to $N_{\alpha,\beta,d}$. The novelty of Theorem~\ref{thm:main-gamma-1} with respect to these results is the joint convergence of $|\mathcal I_n|/n$ and the number of connected components of all fixed sizes, and the tightness of the size of the second connected component, which is crucial to pass from the joint convergence for the number of components to the joint convergence for the sizes of connected components. In particular, the existence of a connected component of order $n$ was left as an open question in \cite{LeJan25}.

\subsection*{Case \texorpdfstring{$\gamma\in(\frac12,1)$}{1/2<gamma<1}.}
Conditionally on $T_{\alpha,\beta}$, consider the Poisson point process $\Xi_{\alpha,T_{\alpha,\beta}}$ on $(0,\infty)$ with intensity 
\[
\alpha \frac{e^{-T_{\alpha,\beta}y}}{y}\,dy, 
\]
and let $Y_2>Y_3>\ldots$ be its atoms, listed in decreasing order. 
(The ordering is well defined because $T_{\alpha,\beta}>0$ almost surely: the process has finitely many atoms above every positive threshold, infinitely many atoms near zero, and no repeated atoms.)

\begin{theorem}\label{T:mesoscopic_components}
Let $\gamma\in(\frac12,1)$. Then 
\begin{equation}\label{eq:mesoscopic_components}
\Big(\frac{|\mathcal C_{n,1}|}{n^\gamma},\Big(\frac{|\mathcal C_{n,k}|}{n^{1-\gamma}}\Big)_{k\geq 2}\Big)\xrightarrow[n\to\infty]{\mathrm{d}}\big(T_{\alpha,\beta},(Y_k)_{k\geq 2}\big)
\end{equation}
with respect to the product topology. 
\end{theorem}
It follows from Theorem~\ref{T:mesoscopic_components} that in the regime $\gamma\in(\frac12,1)$, the largest loops (those with length of order $n^\gamma$) still form the unique largest connected component, but the number of their (self-)intersections is of a smaller order than their total length, which is of order $n^\gamma$, so that the size of the largest component is similar to the total length of all large loops. As it will follow from the proof of Theorem~\ref{T:mesoscopic_components}, the remaining components will each consist of a single simple loop with length of order $n^{1-\gamma}$.

\subsection*{Case \texorpdfstring{$\gamma=\frac12$}{gamma=1/2}.}
Conditionally on $(X_i)_{i\geq 1}$, consider the random graph $G=G_{(X_i)_{i\geq1}}$ on $\N$ in which each  pair $i<j$ is joined by an edge with probability $1-e^{-X_iX_j}$ independently of one another. 
Note that conditionally on $(X_i)_{i\geq 1}$, the expected number of edges in $G$ is $\sum_{i<j}(1-e^{-X_iX_j})\leq \sum_{i<j}X_iX_j\leq T_{\alpha,\beta}^2<\infty$; in particular, $G$ contains infinitely many connected components. For each connected component $D$ of $G$, define the weight $w(D):=\sum_{i\in D}X_i$.
Since
\begin{equation*}
    \sum_D w(D)=\sum_{i\geq1}X_i=T_{\alpha,\beta}<\infty
\end{equation*}
almost surely, we may define the decreasing ordering of the multiset $\{w(D)\}_D$, 
\[
W_{\alpha,\beta,1}\geq W_{\alpha,\beta,2}\geq\ldots.
\]

\begin{theorem}\label{T:critical_components}
Let $\gamma=1/2$. Then
\begin{equation}\label{eq:critical_components}
\Big(\frac{|\mathcal C_{n,k}|}{\sqrt n}\Big)_{k\geq 1}
\xrightarrow[n\to\infty]{\mathrm{d}}
\big(W_{\alpha,\beta,k}\big)_{k\geq 1}
\end{equation}
with respect to the product topology.
\end{theorem}
As follows from Theorem~\ref{T:critical_components}, in the case $\gamma=\frac12$, there is an unbounded number of connected components with size of order $\sqrt{n}$. A random finite number of them contain more than one loop with length of order $\sqrt n$, and the remaining ones have a unique such loop.

\subsection*{Case \texorpdfstring{$\gamma\in(0,\frac12)$}{0<gamma<1/2}.}
When $0<\gamma<1/2$, loops are too short to intersect themselves or one
another with high probability. Consequently, every non-isolated
component is the range of a single simple loop, and the ordered
component sizes are asymptotically equal to the ordered loop lengths.
More precisely, the following convergence holds. 
\begin{theorem}\label{T:small_components}
Let $\gamma\in(0,\frac12)$. Then 
\[
\Big(\frac{|\mathcal C_{n,k}|}{n^\gamma}\Big)_{k\geq 1}\xrightarrow[n\to\infty]{\mathrm{d}}(X_k)_{k\geq 1}
\]
with respect to the product topology. 
\end{theorem}


\smallskip 
It is natural to compare these results with the different regimes of an Erd\H{o}s--R\'{e}nyi random graph $G(n,p)$ as described at the start of this section. For $\gamma \leq 1/2$, the largest components are of comparable mesoscopic size similar to the \textit{critical} ($p=1/n$) regime of $G(n,p)$. The distribution of the limiting rescaled sizes depends only on whether $\gamma = 1/2$ or $\gamma < 1/2$. Taking $\gamma \in (1/2, 1)$ gives a regime that differs from all those of $G(n,p)$ in that there is an unbounded number of mesoscopic components of polynomial size, with the largest component dominating the others. The case $\gamma = 1$ resembles the \textit{supercritical} regime ($p=\lambda/n$ with $\lambda > 1$) in that the largest component $\mathcal{C}_{n,1}$ has linear size and a positive fraction of the vertices lies outside it. However, unlike in an Erd\H{o}s--R\'{e}nyi random graph, the size of the second-largest component is tight in our model. Finally, for $\gamma > 1$, the graph is connected with high probability just as $G(n,p)$ for $p = \lambda \log n/n$ with $\lambda > 1$.



\subsection*{Organization of the paper}
In Section~\ref{sec:preliminaries}, we collect the main notation and technical estimates used in the proofs. The scaling limit of the loop-length process is proven in Section~\ref{sec:loop-length-process}. The subsequent sections treat the component sizes in the regimes $\gamma=1$, $1/2<\gamma<1$, $\gamma=1/2$, and $\gamma<1/2$, respectively; they can be read independently of one another.


\smallskip

\section{Notation and preliminaries}\label{sec:preliminaries}

\subsection{Notation}

Let $[n]=\{1,\ldots, n\}$ and let $K_n$ be the complete graph on $[n]$. 
A based loop in $K_n$ is a sequence $\Dot{\ell}=(v_1,\ldots,v_m)$ with $m\geq2$ and $v_1,\ldots, v_m\in [n]$ such that $v_i\neq v_{i+1}$ for $1\leq i<m$ and $v_m\neq v_1$. 
The equivalence class of $\Dot\ell$ modulo cyclic shifts of its vertices is called a loop and denoted by $\ell$; we write $(\ell(1), \ldots, \ell(m))$ for a rooted representation of $\ell$ obtained by independently choosing its root uniformly at random (we leave the random choice of root implicit in the notation).
For a loop $\ell$, we denote by $|\ell|$ the length of $\ell$ and by $\operatorname{Range}(\ell)$ the range of $\ell$, the set of distinct vertices in $[n]$ visited by $\ell$. For $D\subseteq [n]$, we write 
$\ell\subseteq D$ if $\operatorname{Range}(\ell)\subseteq D$. For $x\in [n]$, we write $x\in \ell$ if $x\in \operatorname{Range}(\ell)$. For loops $\ell$ and $\ell'$, we write $\ell\cap\ell'\neq\varnothing$ if $\operatorname{Range}(\ell)\cap\operatorname{Range}(\ell')\neq\varnothing$.

\smallskip

Let $\alpha,\beta,\gamma>0$. For 
\[
\kappa_{n,\beta,\gamma} = \frac{\beta}{(n-1)^{\gamma}},
\]
we consider the measure $\Dot{\mu}_{n,\beta,\gamma}$ that gives each based loop $\Dot{\ell}=(v_1,\ldots,v_m)$ the weight
\[
\Dot{\mu}_{n,\beta,\gamma}(\Dot{\ell}) = \frac{1}{m}\Big(\frac{1}{1+\kappa}\Big)^m\Big(\frac{1}{n-1}\Big)^m
\]
and denote by $\mu_{n,\beta,\gamma}$ the pushforward of $\Dot{\mu}_{n,\beta,\gamma}$ on the equivalence classes of based loops modulo cyclic shifts of their vertices. 
Let $\mathcal L_{n,\alpha,\beta,\gamma}$ be a Poisson point process of loops with intensity $\alpha\mu_{n,\beta,\gamma}$ and write $\P$ for the law of $\mathcal{L}$. 
In this paper, we study the large-$n$-behavior of the process $\mathcal{L}_{n,\alpha,\beta,\gamma}$ for arbitrary fixed parameters $\alpha,\beta,\gamma>0$. 
\emph{For notational simplicity, we omit $\alpha$, $\beta$ and $\gamma$ from the notation of objects pertaining to $K_n$, and omit the dependence on $n$, unless when proving a convergence result for $n\to\infty$.} In particular, we generally write $\kappa$, $\Dot\mu$, $\mu$ and $\mathcal L$ for $\kappa_{n,\beta,\gamma}$, $\Dot\mu_{n,\beta,\gamma}$, $\mu_{n,\beta,\gamma}$ and $\mathcal L_{n,\alpha,\beta,\gamma}$. 

\smallskip

For $t>0$, we denote by $\mathcal L_{\geq t}$ the Poisson point process of loops from $\mathcal L$ with length at least $t$ and let $\mathcal L_{<t} = \mathcal L\setminus \mathcal L_{\geq t}$. 
Note that $\mathcal L_{\geq t}$ and $\mathcal L_{<t}$ are independent. 
Further, for a set $D\subseteq [n]$, we denote by $\mathcal L^D$ the Poisson point process of loops from $\mathcal L$ contained in $D$, and we define $\mathcal L^D_{\geq t}$ and $\mathcal L^D_{<t}$ as the respective restrictions of $\mathcal L^D$ to the sets of loops of length at least $t$ resp.\ smaller than $t$. 

\smallskip

The Poisson process $\mathcal L$ induces a random subgraph of $K_n$: Two vertices $x$ and $y$ belong to the same connected component if there exist loops $\ell_1,\ldots, \ell_m\in\mathcal L$ such that $x\in \ell_1$, $y\in \ell_m$, and $\ell_i\cap\ell_{i+1}\neq\varnothing$ for all $1\leq i\leq m-1$. 
We denote by $\mathcal I_n$ the set of isolated vertices in this graph, and by $\mathcal C_{n,1},\mathcal C_{n,2},\ldots$ the connected components of size at least $2$ listed in decreasing order of size (with ties broken arbitrarily and $\mathcal C_{n,k}=\varnothing$ if the number of components is smaller than $k$). 

\smallskip

For a nonnegative function $f$ on the space of equivalence classes of loops, we write
\[
    \mu(f) := \sum_{\ell} f(\ell) \mu(\ell).
\]
Campbell's formula (see \cite[Proposition~2.7]{LP18}) gives
\begin{equation}
    \E\Big[\sum_{\ell \in \mathcal{L}} f(\ell)\Big] = \alpha \mu(f). \label{eq:Campbell}
\end{equation}

\smallskip

For $t \in \N$ and $a \in \R$, we define the \textit{falling factorial} $(a)_t = a(a-1)\cdots(a-t+1)$ and set $(a)_0 = 1$. For a finite set $N$, $(|N|)_t$ counts the ordered $t$-tuples of pairwise distinct elements of $N$.
Finally, we say that an event $\mathcal{A}_n$ occurs with high probability if $\P[\mathcal{A}_n] \to 1$ as $n \to \infty$.

\subsection{Loops of given length}

In this section, we study properties of independent loops conditioned on their length. Fix an integer $m\geq2$, and define the probability measure 
\begin{equation} \label{eq:def_Q_m}
\Q_m[A]:=\frac{\mu\bigl(\{\ell:|\ell|=m\}\cap A\bigr)}{\mu(\ell:|\ell|=m)},
\end{equation}
where $A$ is any set of loops on $K_n$. We regard $L$ as the canonical random loop under $\Q_m$. Note that $L$ is uniformly distributed on the set of all loops of length $m$. The vertices visited successively by $L$ have the same distribution as a uniformly chosen proper coloring of the cycle (each vertex has a different color than the adjacent vertices) with $m$ vertices using colors from $[n]$. The number of such proper colorings using colors from a set of size $s\leq n$ is
\begin{equation}\label{eq:cycle_chromatic}
    \chi_m(s)=(s-1)^m+(-1)^m(s-1) = (s-1)\big( (s-1)^{m-1} + (-1)^m\big),
\end{equation}
see, for example, \cite[Exercise~14.7.5]{BM08}. 

\smallskip

The first lemma gives an asymptotic behavior of the size of the range of a random loop.
\begin{lemma}\label{l:range-m}
For any $m\geq 3$, 
\[
\operatorname{Var}_{\Q_m}\big(|\operatorname{Range}(L)|\big)\leq \E_{\Q_m}\big[|\operatorname{Range}(L)|\big]. 
\]
Furthermore, if $m=m(n)\to\infty$, then 
\[
\E_{\Q_m}\big[|\operatorname{Range}(L)|\big] = n\big(1-e^{-\frac mn(1+o(1))}\big)(1+o(1))\geq (1-e^{-1})\min(m,n)(1+o(1)), 
\]
as $n\to\infty$. In particular, 
\[
\frac{|\operatorname{Range}(L)|}{\E_{\Q_m}\big[|\operatorname{Range}(L)|\big]} \xrightarrow[n\to\infty]{\P} 1
\]
under $\Q_m$.
\end{lemma}
\begin{proof}
Let $m\geq 3$. Consider  
\begin{equation*}
B_n=n-|\operatorname{Range}(L)| = \sum_{v \in V(K_n)} \mathds{1}_{\{v \not\in L\}}.
\end{equation*}
Exchangeability of the vertices yields for any distinct vertices $u,v$ that
\begin{align*}
\frac{\mathbb{E}_{\Q_m}[B_n]}{n}& = \Q_m[\operatorname{Range}(L) \cap \{u\} = \varnothing] 
= \frac{\chi_m(n-1)}{\chi_m(n)},\\
\frac{\mathbb{E}_{\Q_m}[B_n(B_n-1)]}{n(n-1)}&= \Q_m[\operatorname{Range}(L) \cap \{u,v\} = \varnothing] = \frac{\chi_m(n-2)}{\chi_m(n)},
\end{align*}
Hence
\begin{eqnarray*}
\operatorname{Var}_{\Q_m}\big(|\operatorname{Range}(L)|\big) 
&= &\operatorname{Var}_{\Q_m}(B_n)\\
&= &n^2 \frac{\chi_m(n-2)\chi_m(n)-\chi_m(n-1)^2}{\chi_m(n)^2} + n\frac{\chi_m(n-1)-\chi_m(n-2)}{\chi_m(n)}.
\end{eqnarray*}
By \eqref{eq:cycle_chromatic} and the fact that the function $f(x) = \frac{(x+1)^s + (-1)^{s+1}}{x^s + (-1)^{s+1}}$ is decreasing for any integer $s\geq 2$ and $x > 1$ (which can be seen, for example, by computing its derivative in cases of even and odd $s$), 
$\chi_m(n)/\chi_m(n-1)$ is (strictly) decreasing in $n$ for any $m\geq 3$. Thus, 
\[
\operatorname{Var}_{\Q_m}\big(|\operatorname{Range}(L)|\big) 
\leq
n\frac{\chi_m(n-1)-\chi_m(n-2)}{\chi_m(n)}.
\]
Furthermore, since the function $g(x) = x^m-(x-1)^m + (-1)^m$ is increasing for $m\geq 2$ and $x\geq 1$, $\chi_m(n-1)-\chi_m(n-2)\leq \chi_m(n)-\chi_m(n-1)$. Hence 
\[
\operatorname{Var}_{\Q_m}\big(|\operatorname{Range}(L)|\big) 
\leq
n \frac{\chi_m(n)-\chi_m(n-1)}{\chi_m(n)} = n - \mathbb{E}_{\Q_m}[B_n] = 
\E_{\Q_m}\big[|\operatorname{Range}(L)|\big].
\]

\smallskip

Next, assume that $m=m(n)\to\infty$. By \eqref{eq:cycle_chromatic},  
\[
\frac{\chi_m(n-1)}{\chi_m(n)}
= e^{-\frac{m}{n-1}(1 + O(\frac{1}{n}))} (1 + O((n-2)^{1-m})).
\]
Thus, 
\begin{eqnarray*}
\E_{\Q_m}\big[|\operatorname{Range}(L)|\big] 
&= &n\Big(1 - e^{-\frac{m}{n-1}(1 + O(\frac{1}{n}))} (1 + O((n-2)^{1-m}))\Big)\\
&= &n\big(1-e^{-\frac mn(1+o(1))}\big)(1+o(1))\\
&\geq &(1-e^{-1})\min(m,n)(1+o(1)).
\end{eqnarray*}

\smallskip

The first two statements of the lemma imply that the variance of $\frac{|\operatorname{Range}(L)|}{\E_{\Q_m}[|\operatorname{Range}(L)|]}$ tends to $0$. Hence, the last statement follows from the Chebyshev inequality. 
\end{proof}
An immediate corollary to Lemma~\ref{l:range-m} is the following asymptotics for the size of the range of macroscopic and mesoscopic loops. 
\begin{corollary}
Let $m=m(n)\to\infty$. If $m/n\to x\in(0,\infty)$, then 
\[
\frac{|\operatorname{Range}(L)|}{n} \xrightarrow[n\to\infty]{\P} 1-e^{-x}
\]
under $\Q_m$. If $m=o(n)$, then 
\[
\frac{|\operatorname{Range}(L)|}{m} \xrightarrow[n\to\infty]{\P} 1
\]
under $\Q_m$.
\end{corollary}

Next, we study pairwise intersections of independent loops of given lengths. In Lemma~\ref{l:two-loops-intersect}, we prove that two independent sufficiently large loops are likely to intersect. In Lemma~\ref{l:intersection-of-loops-sqrt-n}, we obtain a limiting distribution for the number of pairwise intersections of several independent loops with length of order $\sqrt n$. 
For $r \geq 2$ and $m_1,\ldots, m_r\geq 2$, let 
\[
\Q_{(m_1, \ldots, m_r)}= \Q_{m_1}\otimes \cdots\otimes \Q_{m_r},
\]
and denote by $(L_i)_{1 \leq i \leq r}$ independent loops with respective laws $(\Q_{m_i})_{1 \leq i \leq r}$.

\begin{lemma}\label{l:two-loops-intersect}
Let $M_1=M_1(n)\to\infty$ and $M_2=M_2(n)\to\infty$ so that $M_1M_2/n\to\infty$. Then 
\[
\sup_{m_1\geq M_1, m_2\geq M_2}\Q_{(m_1,m_2)}\big[\operatorname{Range}(L_1)\cap\operatorname{Range}(L_2)=\varnothing\big] \longrightarrow 0.
\]
\end{lemma}
\begin{proof}
By Lemma~\ref{l:range-m}, 
\[
\sup_{m_1\geq M_1}\Q_{m_1}\big[|\operatorname{Range}(L_1)|<\frac12\min(M_1,n)\big]\longrightarrow 0.
\]
Furthermore, for any $A\subset [n]$ with $|A|\geq\frac12\min(M_1,n)$, 
\begin{multline*}
\sup_{m_2\geq M_2}\Q_{m_2}\big[\operatorname{Range}(L_2)\cap A = \varnothing\big]
= \sup_{m_2\geq M_2}\frac{\chi_{m_2}(n-|A|)}{\chi_{m_2}(n)}\\
\stackrel{\eqref{eq:cycle_chromatic}}{\leq} 2\sup_{m_2\geq M_2}\Big(1-\frac{|A|}{n}\Big)^{m_2} \leq 2e^{-\frac{M_2 |A|}{n}}
\leq 2e^{-\frac{M_2\min(M_1,n)}{2n}}.
\end{multline*}
Since $M_2\min(M_1,n)/n\to\infty$ by the assumptions on $M_1$ and $M_2$, the result follows. 
\end{proof}

\begin{lemma}\label{l:intersection-of-loops-sqrt-n}
Let $r\geq 2$ and $x_1,\ldots, x_r\in (0,\infty)$. If $m_i/\sqrt n\to x_i$ for all $i$, then 
\[
J_{ij} := \sum_{k =1}^{m_i} \sum_{l =1}^{m_j} \mathds{1}_{\{L_i(k)= L_j(l)\}}, \qquad 1\leq i<j\leq r,
\]
converge jointly in distribution to independent Poisson random variables with respective means $x_ix_j$.
\end{lemma}

\begin{proof}
For $m\geq 2$, let $L$ be a loop with distribution $\Q_m$. Let $U(1),\ldots,U(m)$ be independent and uniform on $[n]$. Conditional on $U(k) \neq U(k+1)$ for all $1 \leq k \leq m-1$ and $U(m) \neq U(1)$, the loop $L$ is distributed as the equivalence class of $(U(1), \ldots, U(m))$. 
By the union bound, the probability of the above event is at least $1 - \frac mn$. Thus, for $m=o(n)$, the unconditioned collection $(U(k))_{1 \leq k \leq m}$ can be seen as a representation of $L$ on an event of probability $1-o(1)$. 

\smallskip

Let $(U_i(k))_{1 \leq i \leq r,\,1 \leq k \leq m_i}$ be independent and uniform on $[n]$ and consider 
\[
\widehat J_{ij} = \sum_{k=1}^{m_i} \sum_{l=1}^{m_j} \mathds{1}_{\{U_i(k) = U_j(l)\}},\qquad 1\leq i<j\leq r.
\]
As just observed, it suffices to prove that $(\widehat J_{ij})_{1\leq i<j\leq r}$ converge jointly in distribution to independent Poisson random variables with respective means $x_ix_j$. For the latter, by the method of moments (see e.g.\ \cite[Section~6.1]{JLR00}), it suffices to prove the convergence of the joint factorial moments, 
\begin{equation}\label{eq:convergence-moments-J-hat}
\E\big[\prod_{i<j}(\widehat{J}_{ij})_{t_{ij}}\big] \longrightarrow 
\prod_{i < j} (x_i x_j)^{t_{ij}},
\end{equation}
for any non-negative integers $(t_{ij})_{i<j}$. 

Let $(t_{ij})_{i<j}$ be non-negative integers. For every $i<j$, let $\mathcal T_{ij}$ be the set of all $t_{ij}$-tuples $\big((k^{ij}_1,l^{ij}_1),\ldots,(k^{ij}_{t_{ij}},l^{ij}_{t_{ij}})\big)$ of pairwise distinct elements of $[m_i]\times[m_j]$, and define the Cartesian product $\mathcal T = \prod_{i<j}\mathcal T_{ij}$. 
Note that 
\begin{eqnarray}
\E\Big[\prod_{i<j}(\widehat{J}_{ij})_{t_{ij}}\Big] 
&= &\E\Big[\sum_{\mathcal T} \prod_{i<j}\prod_{a=1}^{t_{ij}}\mathds{1}_{\{U_i(k^{ij}_a) = U_j(l^{ij}_a)\}}\Big] \nonumber \\
&= &\sum_{\mathcal T}\P\big[U_i(k^{ij}_a) = U_j(l^{ij}_a)\text{ for every }1\leq a\leq t_{ij} \text{ and } i<j \big]. \label{eq:prob_U_i=U_j}
\end{eqnarray}
Let $\mathcal T'$ be the set of those $((k^{ij}_a,l^{ij}_a))_{1\leq a\leq t_{ij}, i<j}\in \mathcal T$ such that for every $1\leq s\leq r$, the elements in the combined family
\[
\big(k_a^{sj}\big)_{1\leq a\leq t_{sj}, j>s}
\quad\text{and}\quad
\big(l_a^{is}\big)_{1\leq a\leq t_{is}, i<s}
\]
are distinct elements of $[m_s]$; in other words, each uniform random variable appears at most once in the equalities under the probability in \eqref{eq:prob_U_i=U_j}. 
Note that 
\[
|\mathcal T'| = \prod_{s=1}^r(m_s)_{d_s},\quad \text{where }d_s= \sum_{j>s}t_{sj} + \sum_{i<s}t_{is},
\]
and for any collection in $\mathcal T'$, the events 
\[
\big\{U_i(k^{ij}_a) = U_j(l^{ij}_a)\big\},\quad 1\leq a\leq t_{ij},\,\, i<j,
\]
are independent and each has probability $1/n$. Thus, 
\begin{multline*}
\sum_{\mathcal T'}\P\big[U_i(k^{ij}_a) = U_j(l^{ij}_a)\text{ for every }1\leq a\leq t_{ij} \text{ and } i<j \big]\\
= n^{-\sum_{i<j}t_{ij}}|\mathcal T'| 
= n^{-\frac12\sum_{s=1}^r d_s}|\mathcal T'| =
\prod_{s=1}^r \frac{(m_s)_{d_s}}{(\sqrt n)^{d_s}}\longrightarrow \prod_{s=1}^r x_s^{d_s} = \prod_{i<j} (x_ix_j)^{t_{ij}}.
\end{multline*}
It remains to prove that 
\begin{equation}\label{eq:convergence-moments-J-hat-error}
\sum_{\mathcal T\setminus \mathcal T'}\P\big[U_i(k^{ij}_a) = U_j(l^{ij}_a)\text{ for every }1\leq a\leq t_{ij} \text{ and } i<j \big] = o(1).
\end{equation}
We index the equalities under the probability by $(i,j,a)$, where $i < j$ and $1 \leq a \leq t_{ij}$, and let $T = \sum_{i<j}t_{ij}$ be the total number of equalities. 
There are $O(T^2)=O(1)$ many pairs of equalities, where the same uniform random variable may appear. Without loss of generality, we may consider a fixed pair of equalities $(i,j_1,a_1)$ and $(i,j_2,a_2)$ with
\begin{equation}
U_i(k^{ij_1}_{a_1}) = U_{j_1}(l^{ij_1}_{a_1})\quad\text{and}\quad 
U_i(k^{ij_2}_{a_2}) = U_{j_2}(l^{ij_2}_{a_2})\quad \text{with }k^{ij_1}_{a_1}=k^{ij_2}_{a_2}, \label{eq:uniforms_share_one_index}
\end{equation}
and $l^{ij_1}_{a_1}\neq l^{ij_2}_{a_2}$ in case $j_1=j_2$; in other words, the variable $U_i(k^{ij_1}_{a_1})$ from the first equality appears again as $U_i(k^{ij_2}_{a_2})$ in another equality (and the two variables on the right-hand side have distinct indices). For each such choice of indices, 
\begin{equation*}
\P\big[
U_i(k^{ij_1}_{a_1}) = U_{j_1}(l^{ij_1}_{a_1}), 
U_i(k^{ij_2}_{a_2}) = U_{j_2}(l^{ij_2}_{a_2})\big]
=\frac{1}{n^2}.
\end{equation*}
By the assumption that $m_i = O(\sqrt{n})$ for each $i$, the sum of these probabilities over the common index $k^{ij_1}_{a_1}=k^{ij_2}_{a_2}\in [m_i]$, and the two indices $l^{ij_1}_{a_1}\in [m_{j_1}]$, $l^{ij_2}_{a_2}\in [m_{j_2}]$ is of order $O(m_i m_{j_1} m_{j_2}/n^2) = O(n^{-1/2})$. 

We now sum successively, in an arbitrary order, over the indices in the remaining $T-2 = O(1)$ equalities in each probability in \eqref{eq:convergence-moments-J-hat-error} by conditioning on the values of all uniform random variables that have appeared so far, starting with those in \eqref{eq:uniforms_share_one_index}. If an equality contains two random variables that have not occurred previously, there are $O((\max_{i} m_i)^2) =O(n)$ choices for their indices, and, conditional on the given values of all uniform random variables that have appeared so far, the probability that they are equal is $1/n$. If exactly one of its random variables has occurred previously, there are $O(T \max_i m_i) = O(T\sqrt n)$ choices for their indices, and the conditional probability of the equality is $1/n$. Lastly, there are only $O(T^2)$ choices where both random variables have occurred previously. 
It follows that the contribution to the sum in \eqref{eq:convergence-moments-J-hat-error} associated with any fixed pair of selected equalities sharing a random variable is $O(n^{-1/2})$. Therefore, the sum in \eqref{eq:convergence-moments-J-hat-error} is of order $O(T^2n^{-1/2}) = o(1)$. 
\end{proof}

\begin{corollary}\label{cor:intersection-graph}
Let $L_1,\ldots, L_r$ be as in Lemma~\ref{l:intersection-of-loops-sqrt-n}. We can associate to the loops their intersection graph $G_n^{(r)}$ with the vertex set $[r]$ and an edge between $i<j$ whenever the loops $L_i$ and $L_j$ intersect. Then, under the assumption of Lemma~\ref{l:intersection-of-loops-sqrt-n}, the graph $G_n^{(r)}$ converges in distribution to the graph $G^{(r)}$ on $[r]$ in which an edge $(i,j)$ occurs with probability $1-e^{-x_ix_j}$ independently of all other edges.
\end{corollary}
\begin{proof}
For $i<j$, let $Y_{ij} = \mathds{1}_{\{J_{ij}\geq 1\}}$. Then $(i,j)$ is an edge in $G_n^{(r)}$ iff $Y_{ij}=1$. By Lemma~\ref{l:intersection-of-loops-sqrt-n}, $(Y_{ij})_{i<j}$ converge jointly to independent Bernoulli random variables with respective parameters $1 - e^{-x_ix_j}$, which gives the convergence of $G_n^{(r)}$ to $G^{(r)}$. 
\end{proof}

\smallskip

\subsection{Loop lengths and ranges} \label{sec:loop-length-range}
In this section, we obtain several auxiliary results about the total length and the total range of the loops from $\mathcal L$. 
Let 
\begin{equation}\label{eq:def-qn}
q_n =q_{n,\beta,\gamma}=(1+\kappa)^{-1} = \Big(1+\frac{\beta}{(n-1)^\gamma}\Big)^{-1}.
\end{equation}
\begin{lemma}\label{l:mu-m}
Let $\gamma>0$. For every $m\geq 2$, 
\begin{equation}\label{eq:length_mass}
\mu(\ell:|\ell|=m)=\frac{q_n^m}{m}\Big(1+\frac{(-1)^m}{(n-1)^{m-1}}\Big)\leq \frac{2q_n^m}{m}.
\end{equation}
In particular, for each $s\in \N$, 
\begin{equation}\label{eq:mu-length-average}
\mu(|\ell|^s) = \sum_{m\geq 2}m^s\mu(\ell:|\ell|=m) \leq 2\sum_{m\geq2} m^{s-1}q_n^m = O(n^{s\gamma}).
\end{equation}
\end{lemma}
\begin{proof}
It suffices to prove \eqref{eq:length_mass}, since \eqref{eq:mu-length-average} is immediate from \eqref{eq:length_mass}. 
Let $P_n$ be the transition matrix of a simple random walk on $K_n$ killed with probability $1-q_n$ at each step, 
\begin{equation}
P_n(x,y) = \frac{q_{n}}{n-1}\mathds{1}_{\{x\neq y\}},\quad x,y\in[n]. \label{eq:transition_mat}
\end{equation}
Note that $P_n=q_nS_n$, where $S_n$ is the transition matrix of a simple random walk on $K_n$ without killing. The eigenvalues of $S_n$ are $1$ and $-1/(n-1)$, the latter with multiplicity $n-1$. Thus, using the formula for the measure of loops of fixed length in terms of the trace of the killed transition matrix from \cite[Section~2.2]{LeJan11},
\[
\mu(\ell:|\ell|=m)=\frac{1}{m}\operatorname{Tr}(P_n^m)=\frac{q_n^m}{m}\Big(1+\frac{(-1)^m}{(n-1)^{m-1}}\Big)\leq \frac{2q_n^m}{m}.\qedhere
\]
\end{proof}

\smallskip

It follows from \eqref{eq:mu-length-average} and the Campbell formula \eqref{eq:Campbell} that 
\[
\E\Big[\sum_{\ell\in \mathcal L}|\ell|\Big] = \alpha\mu(|\ell|) = O(n^\gamma).
\]
The following lemma gives a refinement of this statement for the expected total length of small and large loops. 
\begin{lemma}\label{l:loop-length-small-large}
Let $\gamma>0$. For every $t>0$,
\begin{equation}\label{eq:bound_small_loop_mass}
\E\Big[\sum_{\ell\in \mathcal L_{<t n^\gamma}}|\ell|\Big]\leq 2\alpha t n^\gamma, 
\end{equation}
for all $n\geq 1$, and 
\begin{equation}\label{eq:bound_large_loop_mass}
\E\Big[\sum_{\ell\in \mathcal L_{\geq t n^\gamma}}|\ell|\Big]\leq
\frac{4\alpha}{\beta}e^{-\beta t/2}n^\gamma,
\end{equation}
for all large enough $n$. 
\end{lemma}
\begin{proof}
By the Campbell formula \eqref{eq:Campbell} and \eqref{eq:length_mass}, 
\[
\E\Big[\sum_{\ell\in \mathcal L_{< t n^\gamma}}|\ell|\Big] 
= \alpha\sum_{m=2}^{\lceil t n^\gamma\rceil -1 }m\mu(\ell:|\ell|=m)
\leq 2\alpha \sum_{m=2}^{\lceil t n^\gamma\rceil -1 } q_n^m
\]
and 
\[
\E\Big[\sum_{\ell\in \mathcal L_{\geq t n^\gamma}}|\ell|\Big]
= \alpha\sum_{m=\lceil tn^{\gamma}\rceil}^{\infty} m\mu(\ell:|\ell|=m)
\leq 2\alpha\sum_{m=\lceil tn^{\gamma}\rceil}^{\infty} q_n^m.
\]
Since $q_n\leq 1$, \eqref{eq:bound_small_loop_mass} follows. 
Since $q_n \leq \exp(-\beta /2n^\gamma)$ and $1-q_n \geq \beta/2n^\gamma$ for all large $n$, 
\eqref{eq:bound_large_loop_mass} follows. 
\end{proof}
\begin{corollary}\label{cor:large-loops-intersect}
Let $\gamma>\frac12$. For every $\varepsilon>0$, with high probability, all loops (if any) from $\mathcal L_{\geq \varepsilon n^\gamma}$ intersect pairwise. 
\end{corollary}
\begin{proof}
By \eqref{eq:bound_large_loop_mass}, the number of loops in $\mathcal L_{\geq \varepsilon n^\gamma}$ is tight. Thus, the result follows from Lemma~\ref{l:two-loops-intersect} applied to $M_1=M_2=\varepsilon n^\gamma$. 
\end{proof}

\smallskip

The next lemma gives a relation between the average length and the average range of a loop under $\mu$ for $\gamma<1$.
\begin{lemma}\label{l:difference-length-range}
Let $\gamma\in(0,1)$. Then 
\begin{equation}\label{eq:difference-length-range-1}
\mu(|\ell|) = \mu(|\operatorname{Range}(\ell)|) + O(n^{2\gamma-1}),
\end{equation}
and 
\begin{equation}\label{eq:difference-length-range-2}
\E\big[\sum_{\ell\in\mathcal L}|\ell|\big] = \E\big[|\bigcup_{\ell\in\mathcal L}\operatorname{Range}(\ell)|\big] + O(n^{2\gamma-1}).
\end{equation}
\end{lemma}
\begin{proof}
The second statement easily follows from \eqref{eq:difference-length-range-1} and the Campbell formula \eqref{eq:Campbell}, 
\begin{multline*}
\E\big[\sum_{\ell\in\mathcal L}|\ell|\big] - \E\big[|\bigcup_{\ell\in\mathcal L}\operatorname{Range}(\ell)|\big]=\E\big[\sum_{\ell\in\mathcal L}|\ell|\big] - \sum_{x\in[n]}\P\big[\exists \ell\in\mathcal L: x\in\operatorname{Range}(\ell)\big]\\
\begin{aligned}
&=\,\,\alpha \mu(|\ell|) - \sum_{x\in[n]}\big(1 - e^{-\alpha\mu(x\in \operatorname{Range}(\ell))}\big)\\ 
&\leq\,\,\alpha\mu(|\ell|) - \sum_{x\in[n]}\Big(\alpha\mu(x\in \operatorname{Range}(\ell)) - \frac12\alpha^2\mu(x\in \operatorname{Range}(\ell))^2\Big)\\
&=\,\,\alpha\mu(|\ell|) - \alpha\mu(|\operatorname{Range}(\ell)|) + \frac{\alpha^2}{2n}\mu(|\operatorname{Range}(\ell)|)^2= O(n^{2\gamma-1}),
\end{aligned}
\end{multline*}
where the last equality follows from \eqref{eq:difference-length-range-1} and \eqref{eq:mu-length-average}.

\smallskip

It remains to prove \eqref{eq:difference-length-range-1}. 
Note that for any loop $\ell$, 
\[
|\ell| - |\operatorname{Range}(\ell)| \leq \sum_{i\neq j}\mathds{1}_{\{\ell(i)=\ell(j)\}}. 
\]
Indeed, if the loop $\ell$ visits a vertex exactly $s\geq 1$ times, then that vertex contributes $s-1$ to $|\ell| - |\operatorname{Range}(\ell)|$ and $s(s-1)$ to $\sum_{i \neq j} \mathds{1}_{\{\ell(i) = \ell(j)\}}$. Therefore,
\begin{eqnarray*}
\mu(|\ell|) - \mu(|\operatorname{Range}(\ell)|)
&\leq &\mu\Big(\sum_{i \neq j} \mathds{1}_{\{\ell(i) = \ell(j)\}}\Big)\\
&= &\sum_{m\geq 2}\mu(\ell:|\ell|=m)\sum_{1\leq i\neq j\leq m}\Q_m[L(i)=L(j)]\\
&= &\sum_{m\geq 2}m\mu(\ell:|\ell|=m)\sum_{3\leq i\leq m-1}\Q_m[L(1)=L(i)],
\end{eqnarray*}
where $\Q_m$ is defined in \eqref{eq:def_Q_m}. 
Recall that under $\Q_m$, the loop $L$ can be viewed as a uniformly chosen proper coloring of the cycle of length $m$. For $3 \leq i \leq m-1$, the number of proper colorings where $L(1)$ and $L(i)$ have the same color is
\begin{equation*}
    \frac{\chi_{i-1}(n) \chi_{m-i+1}(n)}{n}.
\end{equation*}
Indeed, fix a color $c \in [n]$ and suppose $L(1)$ and $L(i)$ have the color $c$. This creates a coloring of two cycles, one with $i-1$ edges, and one with $m-i+1$ edges. By symmetry, there are $\chi_{i-1}(n)/n$ and $\chi_{m-i+1}(n)/n$ many colorings that have the color $c$ specified at one vertex. Summing over the number of colors gives the identity. As there are $\chi_m(n)$ total colorings, we obtain
\begin{equation}
    \Q_m[L(1) = L(i)] = \frac{\chi_{i-1}(n) \chi_{m-i+1}(n)}{n \chi_m(n)} \leq \frac{4}{n}. \label{eq:intersect_same}
\end{equation}
Thus, 
\[
\mu(|\ell|) - \mu(|\operatorname{Range}(\ell)|)\leq \frac4n\sum_{m\geq 2}m^2\mu(\ell:|\ell|=m)
\stackrel{\eqref{eq:mu-length-average}}= O(n^{2\gamma-1}).\qedhere
\]
\end{proof}
\begin{corollary}\label{cor:loops-gamma<1/2}
For any $\gamma<\frac12$, the loops in $\mathcal L$ are simple and pairwise disjoint with high probability. 
\end{corollary}
\begin{proof}
Let $\mathcal G$ be the event that all loops in $\mathcal L$ are simple and pairwise disjoint. Then by Lemma~\ref{l:difference-length-range} and the Markov inequality, 
\begin{align*}
\P[\mathcal G^c]&\leq \P\Big[\sum_{\ell\in\mathcal L}|\ell| - |\bigcup_{\ell\in\mathcal L}\operatorname{Range}(\ell)|\geq 1\Big]
\leq \E\Big[\sum_{\ell\in\mathcal L}|\ell| - |\bigcup_{\ell\in\mathcal L}\operatorname{Range}(\ell)|\Big]\\ 
&= O(n^{2\gamma-1}) = o(1).\qedhere
\end{align*}
\end{proof}

\subsection{Length and range of loops contained in a subset of \texorpdfstring{$K_n$}{Kn}}
In this section, we obtain several auxiliary results about the total length and the total range of loops contained in a subset $D$ of $[n]$. Recall the definition of $q_n$ from \eqref{eq:def-qn}. 
\begin{lemma}\label{l:mu-m-D}
Let $\gamma>0$. For every $m\geq 2$ and $D\subseteq [n]$, 
\begin{equation}\label{eq:mass_range}
\mu(\ell:|\ell|=m,\ \ell\subseteq D)
=\frac{q_n^m}{m(n-1)^m}\bigl((|D|-1)^m+(-1)^m(|D|-1)\bigr) \leq \frac{2q_n^m}{m}\Big(\frac{|D|-1}{n-1}\Big)^m
\end{equation}
and 
\begin{equation}\label{eq:mu-D-total-mass}
\mu(\ell:\ell\subseteq D) = - \log \Big[\Big(1 - \frac{q_n(|D|-1)}{n-1}\Big)\Big(1 + \frac{q_n}{n-1}\Big)^{|D|-1}\Big]
\end{equation}
\end{lemma}
\begin{proof}
Recall the definition of the transition matrix $P_n$ from \eqref{eq:transition_mat}, and let $P_n|_D$ be the submatrix of $P_n$ indexed by $D$. The eigenvalues of $P_n|_D$ are $q_n(|D|-1)/(n-1)$ and $-q_n/(n-1)$, the latter with multiplicity $|D|-1$. By \cite[Section~2.2]{LeJan11}, 
\[
\mu(\ell:|\ell|=m,\ \ell\subseteq D)
=\frac{1}{m}\operatorname{Tr}\bigl((P_{n}|_D)^m\bigr)\quad\text{and}\quad
\mu(\ell:\ell\subseteq D)=-\log\det(I-P_n|_D),
\]
from which \eqref{eq:mass_range} and \eqref{eq:mu-D-total-mass} immediately follow. 
\end{proof}

\smallskip

\begin{lemma}\label{l:length-loop-in-D}
Let $\gamma>0$. For every $D\subset [n]$,
\[
\E\big[\sum_{\ell\in\mathcal L^D}|\ell|\big] = \alpha\sum_{m\geq 2}m\mu(\ell:|\ell|=m, \ell\subseteq D) \leq 2\alpha\frac{n}{n-|D|}
\]
and 
\[
\operatorname{Var}\big(\sum_{\ell\in\mathcal L^D}|\ell|\big)
= \alpha\sum_{m\geq 2}m^2\mu(\ell:|\ell|=m, \ell\subseteq D) \leq 2\alpha\Big(\frac{n}{n-|D|}\Big)^2.
\]
\end{lemma}
\begin{proof}
By the definition of the Poisson point process $\mathcal{L}$ and \eqref{eq:mass_range},
\begin{eqnarray*}
\E\big[\sum_{\ell\in\mathcal L^D}|\ell|\big] &= &\E\Big[\sum_{m\geq 2}m|\{\ell\in \mathcal L^D:|\ell|=m\}|\Big]\\
&= &\alpha\sum_{m\geq 2}m\mu\big(\ell:|\ell|=m, \ell\subseteq D\big)
\leq 2\alpha\sum_{m\geq 2}\rho_n^m,
\end{eqnarray*}
where $\rho_n=q_n(|D|-1)/(n-1)$.
Similarly, by \eqref{eq:mass_range}, the independence of sets of loops of different lengths, and the Bienaymé formula, 
\[
\operatorname{Var}\big(\sum_{\ell\in\mathcal L^D}|\ell|\big) = \alpha\sum_{m\geq 2}m^2\mu\big(\ell:|\ell|=m, \ell\subseteq D\big)
\leq 2\alpha\sum_{m\geq 2}m\rho_n^m.
\]
Note that 
\[
1 - \rho_n = 1 - q_n\frac{|D|-1}{n-1} 
=\frac{n-|D|}{n-1}+(1-q_n)\Big(1-\frac{n-|D|}{n-1}\Big)
\geq\frac{n-|D|}{n-1}\geq \frac{n-|D|}{n}.
\]
Thus, 
\[
\E\big[\sum_{\ell\in\mathcal L^D}|\ell|\big]\leq 2\alpha\frac{n}{n-|D|}\quad\text{and}\quad
\operatorname{Var}\big(\sum_{\ell\in\mathcal L^D}|\ell|\big)\leq 2\alpha\Big(\frac{n}{n-|D|}\Big)^2.\qedhere
\]
\end{proof}

\smallskip

The next lemma is an analogue of Lemma~\ref{l:difference-length-range} for loops restricted to $D$. 
\begin{lemma}\label{l:difference-length-range-D}
Let $\gamma>0$. For every $D\subset [n]$,
\begin{equation}\label{eq:difference-length-range-D-1}
\mu(|\ell| \mathds{1}_{\{\ell\subseteq D\}}) \leq \mu(|\operatorname{Range}(\ell)|\mathds{1}_{\{\ell\subseteq D\}}) + \frac{8n^2}{|D||D^c|^2},
\end{equation}
and 
\begin{equation}\label{eq:difference-length-range-D-2}
\E\big[\sum_{\ell\in\mathcal L^D}|\ell|\big] \leq \E\big[|\bigcup_{\ell\in\mathcal L^D}\operatorname{Range}(\ell)|\big] + (8\alpha+2\alpha^2)\frac{n^2}{|D||D^c|^2}. 
\end{equation}
\end{lemma}
\begin{proof}
The proof is very similar to the proof of Lemma~\ref{l:difference-length-range}. 
The second statement follows from \eqref{eq:difference-length-range-D-1} and the Campbell formula \eqref{eq:Campbell}, 
\begin{multline*}
\E\big[\sum_{\ell\in\mathcal L^D}|\ell|\big] - \E\big[|\bigcup_{\ell\in\mathcal L^D}\operatorname{Range}(\ell)|\big]
=\E\big[\sum_{\ell\in\mathcal L^D}|\ell|\big] - \sum_{x\in D}\P\big[\exists \ell\in\mathcal L^D: x\in\ell\big]\\
\begin{aligned}
&=\,\,\alpha \mu(|\ell|\mathds{1}_{\{\ell\subseteq D\}}) - \sum_{x\in D}\big(1 - e^{-\alpha\mu(\ell:x\in \ell\subseteq D)}\big)\\ 
&\leq\,\,\alpha\mu(|\ell| \mathds{1}_{\{\ell\subseteq D\}}) - \sum_{x\in D}\Big(\alpha\mu(\ell:x\in \ell\subseteq D) - \frac{\alpha^2}{2}\mu(\ell:x\in\ell\subseteq D)^2\Big)\\
&=\,\,\alpha\mu(|\ell| \mathds{1}_{\{\ell\subseteq D\}}) - \alpha\mu(|\operatorname{Range}(\ell)| \mathds{1}_{\{\ell\subseteq D\}}) + \frac{\alpha^2}{2|D|}\mu(|\operatorname{Range}(\ell)|, \ell\subseteq D)^2.
\end{aligned}
\end{multline*}
By Lemma~\ref{l:length-loop-in-D}, 
\[
\mu(|\operatorname{Range}(\ell)| \mathds{1}_{\{\ell\subseteq D\}}) \leq \mu(|\ell| \mathds{1}_{\{\ell\subseteq D\}}) =  \sum_{m\geq 2}m\mu(\ell:|\ell|=m,\ell\subseteq D) \leq \frac{2n}{|D^c|}. 
\]
Thus, \eqref{eq:difference-length-range-D-2} follows from \eqref{eq:difference-length-range-D-1}. 

\smallskip

It remains to prove \eqref{eq:difference-length-range-D-1}. Let $\Q_{D,m}$ denote the uniform measure on the set of loops of length $m$ contained in $D$ (see also \eqref{eq:def_Q_m}). As in the proof of \eqref{eq:difference-length-range-1}, 
\begin{multline*}
\mu(|\ell| \mathds{1}_{\{\ell\subseteq D\}}) - \mu(|\operatorname{Range}(\ell)| \mathds{1}_{\{\ell\subseteq D\}})
\leq \mu\Big(\sum_{i \neq j} \mathds{1}_{\{\ell(i) = \ell(j)\}} \cdot \mathds{1}_{\{\ell\subseteq D\}}\Big)\\
\begin{aligned}
&=\,\, \sum_{m\geq 2}\mu(\ell:|\ell|=m, \ell\subseteq D)\sum_{1\leq i\neq j\leq m}\Q_{D,m}[L(i)=L(j)]\\
&=\,\, \sum_{m\geq 2}m\mu(\ell:|\ell|=m,\ell\subseteq D)\sum_{3\leq i\leq m-1}\Q_{D,m}[L(1)=L(i)].
\end{aligned}
\end{multline*}
By \eqref{eq:intersect_same}, with $n$ replaced by $|D|$, 
$\Q_{D,m}[L(1)=L(i)]\leq 4/|D|$. Thus, by Lemma~\ref{l:length-loop-in-D}, 
\[
\mu(|\ell| \mathds{1}_{\{\ell\subseteq D\}}) - \mu(|\operatorname{Range}(\ell)| \mathds{1}_{\{\ell\subseteq D\}})
\leq 
\frac{4}{|D|}\sum_{m\geq 2}m^2\mu(\ell:|\ell|=m,\ell\subseteq D)\leq \frac{8n^2}{|D||D^c|^2}.\qedhere
\]
\end{proof}
\begin{corollary}\label{cor:loops-avoiding-large-set}
Let $\gamma > 0$. If $A_n$ are deterministic subsets of $[n]$ with $\lim\limits_{n\to\infty}\frac{|A_n|}{\sqrt n} = \infty$, then with high probability, all loops in $\mathcal L^{A_n^c}$ are simple, have pairwise disjoint ranges and length smaller than $\sqrt n$.
\end{corollary}
\begin{proof}
Without loss of generality, 
we may assume that $|A_n|\leq \frac12 n$, since otherwise we can pass to a subset of $A_n$.  As in the proof of Corollary~\ref{cor:loops-gamma<1/2}, the probability that there is a loop in $\mathcal L^{A_n^c}$ which is not simple or that two loops from $\mathcal L^{A_n^c}$ intersect is bounded from above by 
\[
\E\Big[\sum_{\ell\in\mathcal L^{A_n^c}}|\ell| - |\bigcup_{\ell\in\mathcal L^{A_n^c}}\operatorname{Range}(\ell)|\Big]\leq (8\alpha+2\alpha^2)\frac{n^2}{|A_n^c||A_n|^2}\xrightarrow[n\to\infty]{}0,
\]
where the bound on the expectation follows from Lemma~\ref{l:difference-length-range-D}, applied to $D=A_n^c$.

Finally, by Lemma~\ref{l:length-loop-in-D}, 
\[
\P\big[\exists \ell\in \mathcal L^{A_n^c}: |\ell|\geq \sqrt n\big] 
\leq \P\Big[\sum_{\ell\in\mathcal L^{A_n^c}}|\ell|\geq \sqrt n\Big]
\leq \frac{1}{\sqrt n}\E\Big[\sum_{\ell\in\mathcal L^{A_n^c}}|\ell|\Big]
\leq \frac{2\alpha n}{|A_n|\sqrt n}\xrightarrow[n\to\infty]{}0.\qedhere
\]
\end{proof}


\smallskip

\section{The loop-length point process}\label{sec:loop-length-process}
In this section, we prove Theorem~\ref{T:PPP_converge} and give an analog of Theorem~\ref{T:PPP_converge} for Poisson processes of loops with $\gamma\in(\frac12,1)$ restricted to avoid a large set, see Theorem~\ref{thm:PPP-convergence-avoiding}. While Theorem~\ref{T:PPP_converge} implies that the longest loop has length of order $n^\gamma$, Theorem~\ref{thm:PPP-convergence-avoiding} yields that the longest loop that avoids a deterministic set of size of order $n^\gamma$ has length of order $n^{1-\gamma}$. 

\begin{proof}[Proof of Theorem~\ref{T:PPP_converge}]
Let $\Xi_n$ be the point process $\sum_{\ell\in\mathcal{L}}\delta_{|\ell|/n^\gamma}$.
Note that $\Xi_n$ is a Poisson process, since it is the image of the Poisson process $\mathcal L$ under the map $\ell\mapsto |\ell|/n^\gamma$, and denote by $\mathcal M_n$ its intensity measure. We first prove that $\Xi_n$ converges weakly to $\Xi_{\alpha,\beta}$ (with respect to the vague topology).  
The weak convergence of Poisson processes is equivalent to the vague convergence of their intensity measures (see e.g.\ \cite[Theorem~4.11]{Kal17}). 
For any $f\in C_c((0,\infty))$ and $0<a<b<\infty$ such that $\operatorname{supp}(f)\subseteq[a,b]$, by \eqref{eq:length_mass},
\begin{equation*}
    \int f(x)\mathcal{M}_n(dx) = \frac{\alpha}{n^\gamma}\sum_{m=\lceil an^\gamma\rceil}^{\lfloor bn^\gamma\rfloor}\frac{f(m/n^\gamma)}{m/n^\gamma}q_n^m +\frac{\alpha}{n^\gamma}\sum_{m=\lceil an^\gamma\rceil}^{\lfloor bn^\gamma\rfloor}\frac{f(m/n^\gamma)}{m/n^\gamma}q_n^m\frac{(-1)^m}{(n-1)^{m-1}}.
\end{equation*}
Since $q_n^m=e^{-\beta m/n^\gamma+o(1)}$ uniformly for $m\in[an^\gamma,bn^\gamma]$, the first term is asymptotically a Riemann sum converging to
\begin{equation*}
    \alpha\int_a^b f(x)\frac{e^{-\beta x}}{x}\,dx,
\end{equation*}
and the second term tends to zero. Thus, $\mathcal M_n$ converges vaguely to the intensity measure of $\Xi_{\alpha,\beta}$, as required. 

\smallskip

Next, we prove the joint convergence of $\Xi_n$ and the rescaled total loop length. 
Let $T_n = \frac{1}{n^\gamma}\sum_{\ell\in\mathcal L}|\ell|$ and note that $T_n= \int_0^\infty x \Xi_n(dx)$. For fixed $0<\varepsilon<M<\infty$, almost surely $\Xi_{\alpha, \beta}$ contains no atoms at $\varepsilon$ and $M$, so that the continuous mapping theorem gives
\begin{equation*}
    \Big(\Xi_n,\int_\varepsilon^M x\Xi_n(dx)\Big)
    \xrightarrow{\mathrm{d}}
    \Big(\Xi_{\alpha,\beta},\int_\varepsilon^Mx\Xi_{\alpha,\beta}(dx)\Big).
\end{equation*}
By Lemma~\ref{l:loop-length-small-large} and Markov's inequality, for every $\eta>0$,
\begin{equation*}
    \limsup_{n\to\infty}\P\Big[\Big|T_n-\int_\varepsilon^M x\Xi_n(dx)\Big|>\eta\Big]
    \leq\frac{1}{\eta}\Big(2\alpha\varepsilon+\frac{4\alpha}{\beta}e^{-\beta M/2}\Big).
\end{equation*}
The same bound holds with $\Xi_n$ and $T_n$ replaced by $\Xi_{\alpha,\beta}$ and $\int_0^\infty x\Xi_{\alpha,\beta}(dx)$. Letting first $n\to\infty$, then $\varepsilon\downarrow0$ and $M\to\infty$ proves that $(\Xi_n,T_n)$ converges jointly to $\bigl(\Xi_{\alpha,\beta},\int_0^\infty x\Xi_{\alpha,\beta}(dx)\bigr)$. 

\smallskip

Finally, since $\mathcal M_n$ converges vaguely to the measure with density $\alpha \frac{e^{-\beta x}}{x}$ and for every $M\geq 1$ and all sufficiently large $n$,
\begin{equation*}
    \mathcal{M}_n((M,\infty)) = \E\big[|\{\ell\in \mathcal L: |\ell|>Mn^\gamma\}|\big]\leq
    \frac1M\E\Big[\sum_{\ell\in \mathcal L_{\geq M n^\gamma}}\frac{|\ell|}{n^\gamma}\Big]
    \stackrel{\eqref{eq:bound_large_loop_mass}}\leq\frac{4\alpha}{\beta M}e^{-\beta M/2}, 
\end{equation*}
we obtain that $\mathcal{M}_n((t,\infty))\to \Lambda_{\alpha, \beta}(t) := \alpha\int_t^\infty\frac{e^{-\beta x}}{x}\,dx$ for all $t>0$.
Consequently,
\begin{equation*}
\P\Big[\frac{L_{\max}}{n^\gamma}\leq t\Big] = 
\P\big[\nexists \ell : |\ell| > tn^\gamma\big] = \P\big[\Xi_n((t,\infty))=0\big] = e^{-\mathcal M_n((t,\infty))}\to e^{-\Lambda_{\alpha, \beta}(t)},
\end{equation*}
proving \eqref{eq:longest_loop}.
\end{proof}
\begin{remark}\label{rem:T-alpha-beta-law}
The random variable $T_{\alpha,\beta}$ is distributed as a $\operatorname{Gamma}(\alpha, \beta)$ random variable with shape $\alpha$ and rate $\beta$. Indeed, the formula for the Laplace functional of $\Xi_{\alpha,\beta}$ (see \cite[Theorem~3.9]{LP18}) gives
\begin{equation*}
    \E\Big[\exp\Big\{-s\int_0^\infty x\Xi_{\alpha,\beta}(dx)\Big\}\Big]=\exp\Big\{-\alpha\int_0^\infty(1-e^{-sx})\frac{e^{-\beta x}}{x}\,dx\Big\}=\Big(\frac{\beta}{\beta+s}\Big)^\alpha,
\end{equation*}
which is the Laplace transform of $\operatorname{Gamma}(\alpha,\beta)$.
\end{remark}

\smallskip

We now prove a version of Theorem~\ref{T:PPP_converge} for loops that avoid a set $A_n$. In the proof of Theorem~\ref{T:mesoscopic_components}, the role of $A_n$ is played by the union of the components containing loops of length of order $n^\gamma$.

\begin{theorem}\label{thm:PPP-convergence-avoiding}
Let $\gamma\in(\frac12,1)$. Let $A_n$ be deterministic subsets of $[n]$ with $\lim\limits_{n\to\infty}\frac{|A_n|}{n^\gamma} = T\in(0,\infty)$. 
Let $\Xi_{\alpha,T}$ be a Poisson point process with intensity $\alpha e^{-Tx}dx/x$.
Then 
\[
\Big(\sum_{\ell\in \mathcal L^{A_n^c}}\delta_{|\ell|/n^{1-\gamma}}, 
\frac{1}{n^{1-\gamma}}\sum_{\ell\in \mathcal L^{A_n^c}}|\ell|\Big) \xrightarrow{\mathrm{d}}\Big(\Xi_{\alpha,T}, \int x\Xi_{\alpha,T}(dx)\Big)
\]
in the product of the space of locally finite point measures on $(0,\infty)$, equipped with the vague topology, and $\R$ with its usual topology. 
\end{theorem}
\begin{proof}
The proof is similar to the proof of Theorem~\ref{T:PPP_converge}. 
Let $\mathcal M_n$ be the intensity measure of the Poisson process $\sum_{\ell\in\mathcal L^{A_n^c}}\delta_{|\ell|/n^{1-\gamma}}$. 
It suffices to prove that $\mathcal M_n$ converges vaguely to the intensity measure of $\Xi_{\alpha,T}$. 
For any $f\in C_c((0,\infty))$ and $0<a<b<\infty$ such that $\operatorname{supp}(f)\subseteq[a,b]$, by \eqref{eq:mass_range},
\begin{equation*}
\int f(x)\mathcal M_n(dx) 
= \frac{\alpha}{n^{1-\gamma}} \sum_{m=\lceil an^{1-\gamma}\rceil}^{\lfloor bn^{1-\gamma}\rfloor} \frac{f(m/n^{1-\gamma})}{m/n^{1-\gamma}} q_n^m \Big[\frac{(n-|A_n|-1)^m}{(n-1)^m} + \frac{(-1)^m(n-|A_n|-1)}{(n-1)^m}\Big].
\end{equation*}
Note that $q_n^m=1 + o(1)$ and $(1 - |A_n|/(n-1))^m = e^{-Tm/n^{1-\gamma} + o(1)}$
uniformly for $m\in[an^{1-\gamma},bn^{1-\gamma}]$. Thus, the above sum is asymptotically a Riemann sum converging to
\begin{equation*}
    \alpha\int_a^b f(x)\frac{e^{-T x}}{x}\,dx,
\end{equation*}
as required. 

The joint convergence of the loop-length process and the rescaled total length of the loops that avoid $A_n$ follows from a similar truncation argument as in the proof of Theorem~\ref{T:PPP_converge}, and we omit the details. 
\end{proof}


\smallskip

\section{Case \texorpdfstring{$\gamma=1$}{gamma=1}: Proof of Theorem~\ref{thm:main-gamma-1}}

To prove Theorem~\ref{thm:main-gamma-1}, we first show in Proposition~\ref{prop:finite-size-components-gamma-1} that the joint distribution of the density of the isolated vertices and the number of components of given sizes converge in distribution with respect to the product topology, and then prove in Proposition~\ref{prop:tightness-gamma-1} that the total size of components $(\mathcal C_{n,k})_{k\geq 2}$ is tight.

\subsection{Fixed finite components}
In this subsection, we identify the limiting joint distribution of the number of components of given sizes. For $d\geq 1$, let $N_{n,d}$ denote the number of components of size $d$; in particular, $N_{n,1} = |\mathcal I_n|$ is the number of isolated vertices. Recall the random variables $(N_{\alpha,\beta,d})_{d\geq 2}$ defined in \eqref{def:N_d}.

\begin{proposition}\label{prop:finite-size-components-gamma-1}
Let $\gamma=1$. Then 
\[
\Big(\frac{|\mathcal I_n|}n, \big(N_{n,d}\big)_{d\geq 2}\Big)\xrightarrow[n\to\infty]{\mathrm{d}}\Big(R_{\alpha,\beta},\big(N_{\alpha,\beta,d}\big)_{d\geq 2}\Big)
\]
with respect to the product topology.
\end{proposition}
\begin{proof}
We need to prove that for any $D\geq 2$, 
\begin{equation}\label{eq:finite-size-components-gamma-1}
\Big(\frac{|\mathcal I_n|}n, \big(N_{n,d}\big)_{2\leq d\leq D}\Big)\xrightarrow[n\to\infty]{\mathrm{d}}\Big(R_{\alpha,\beta},\big(N_{\alpha,\beta,d}\big)_{2\leq d\leq D}\Big).
\end{equation}
It was proven in \cite{LeJan25} by the method of moments that $\frac{|\mathcal I_n|}n\xrightarrow[n\to\infty]{\mathrm{d}}R_{\alpha,\beta}$ and for any $d\geq 2$, $N_{n,d}\xrightarrow[n\to\infty]{\mathrm{d}} N_{\alpha,\beta,d}$. Our proof is an adaptation of those proofs. 

\smallskip

Fix $D\geq 2$ and nonnegative integers $k_1,\ldots,k_D$ and let $s=\sum_{d=1}^Ddk_d$. 
For each $d$, $(N_{n,d})_{k_d}$ counts ordered collections of $k_d$ distinct components of size $d$ (with the convention that $(N_{n,d})_0 = 1$). Thus, 
\[
\E\Big[\prod_{d=1}^D(N_{n,d})_{k_d}\Big]=\sum \P\big[A_{d,a}\text{ is a component for every } 1\leq d\leq D, 1 \leq a \leq k_d \big],
\]
where the sum is over all ordered collections of pairwise disjoint subsets $(A_{d,a})_{1\leq d\leq D,\,1\leq a\leq k_d}$ of $[n]$ with $|A_{d,a}|=d$. There are
\begin{equation*}
    \frac{(n)_s}{\prod_{d=1}^D(d!)^{k_d}}
\end{equation*}
possible such families, hence, by exchangeability, for any fixed family $(A_{d,a})_{1\leq d\leq D,\,1\leq a\leq k_d}$,
\[
\E\Big[\prod_{d=1}^D(N_{n,d})_{k_d}\Big]=\frac{(n)_s}{\prod_{d=1}^D(d!)^{k_d}} \P\big[A_{d,a}\text{ is a component for every } 1\leq d\leq D, 1 \leq a \leq k_d \big].
\]
Using the fact that the restrictions of $\mathcal L$ to the loops contained in $A_{d,a}$ are independent Poisson processes, we obtain that 
\begin{multline*}
\P\big[A_{d,a}\text{ is a component for every } 1\leq d\leq D, 1 \leq a \leq k_d \big]\\
\begin{aligned}
&=\,\,\P\Big[\bigcap_{d=1}^D\bigcap_{a=1}^{k_d}\Big\{\begin{array}{c}\text{$A_{d,a}$ is connected by loops contained in $A_{d,a}$ and}\\ \text{there is no loop intersecting both $A_{d,a}$ and $A_{d,a}^c$}\end{array}\Big\}\Big]\\
&=\,\,\P\big[\bigcup_{d=1}^D\bigcup_{a=1}^{k_d}A_{d,a}\subseteq \mathcal I_n]\prod_{d=2}^D\prod_{a=1}^{k_d}\frac{\P\big[A_{d,a}\text{ is connected by loops contained in }A_{d,a}\big]}{\P\big[\text{there are no loops contained in }A_{d,a}\big]}.
\end{aligned}
\end{multline*}
Let $A = \bigcup_{d=1}^D\bigcup_{a=1}^{k_d}A_{d,a}$. By \eqref{eq:mu-D-total-mass},
\begin{eqnarray*}
\P\big[A\subseteq \mathcal I_n] 
&=&\P\big[\nexists \ell\,:\,\ell\cap A\neq\varnothing\big] = e^{-\alpha\mu(\ell\,:\,\ell\cap A\neq \varnothing)} = e^{-\alpha\mu(\ell\,:\,\ell\subseteq [n]) + \alpha\mu(\ell\,:\,\ell\subseteq A^c)}\\
&=&\bigg[\frac{(1-q_n)\big(1+\frac{q_n}{n-1}\big)^{n-1}}{\big(1 - q_n\frac{|A^c|-1}{n-1}\big)\big(1 + \frac{q_n}{n-1}\big)^{|A^c|-1}}\bigg]^\alpha\\
&= &\bigg[\frac{1-q_n}{1-q_n(n-s-1)/(n-1)}\bigg(1+\frac{q_n}{n-1}\bigg)^s\bigg]^\alpha\longrightarrow\bigg(\frac{\beta}{\beta+s}\bigg)^\alpha,
\end{eqnarray*}
and, for each $2\leq d\leq D$ and $1\leq a\leq k_d$, 
\begin{multline*}
\P\big[\text{there are no loops contained in }A_{d,a}\big] 
= e^{-\alpha\mu(\ell\,:\,\ell\subseteq A_{d,a})}\\
= \Big[\big(1 - q_n\frac{|A_{d,a}| - 1}{n-1}\big)\big(1 + \frac{q_n}{n-1}\big)^{|A_{d,a}|-1}\Big]^\alpha 
=\Big[\big(1 - q_n\frac{d-1}{n-1}\big)\big(1 + \frac{q_n}{n-1}\big)^{d-1}\Big]^\alpha
\longrightarrow 1.
\end{multline*}
Finally, it is proven in \cite[Lemma~2]{LeJan25} that for any set $K\subseteq [n]$ with $|K|=k$, 
\begin{multline*}
\P\big[K\text{ is connected by loops contained in }K\big]\\ 
\begin{aligned}
&=\,\, \P\big[\text{exactly one of the $(k-1)!$ $k$-gons covering $K$ is in $\mathcal L$}\big](1+o(1))\\
&=\,\, \alpha(k-1)!n^{-k}(1+o(1)).
\end{aligned}
\end{multline*}
Therefore, 
\begin{eqnarray}\label{eq:mixed-moments-gamma-1}
\E\Big[\prod_{d=1}^D(N_{n,d})_{k_d}\Big]
&= &\frac{(n)_s}{\prod_{d=1}^D(d!)^{k_d}} \bigg(\frac{\beta}{\beta+s}\bigg)^\alpha \prod_{d=2}^D\prod_{a=1}^{k_d} \Big(\alpha (d-1)! n^{-d}\Big)(1+o(1))\nonumber\\
&= &\Big(\frac{\beta}{\beta+s}\Big)^\alpha n^{k_1}\prod_{d=2}^D\Big(\frac{\alpha}{d}\Big)^{k_d}(1+o(1)).
\end{eqnarray}
Hence,
\[
\E\Big[\frac{(|\mathcal I_n|)_{k_1}}{n^{k_1}}\prod_{d=2}^D(N_{n,d})_{k_d}\Big]\longrightarrow \Big(\frac{\beta}{\beta+s}\Big)^\alpha \prod_{d=2}^D\Big(\frac{\alpha}{d}\Big)^{k_d}.
\]
Since the difference between $(|\mathcal I_n|)_{k_1}$ and $|\mathcal I_n|^{k_1}$ is $O_{k_1}(n^{k_1-1})$, we obtain that 
\[
\E\Big[\frac{|\mathcal I_n|^{k_1}}{n^{k_1}}\prod_{d=2}^D(N_{n,d})_{k_d}\Big]\longrightarrow \Big(\frac{\beta}{\beta+s}\Big)^\alpha \prod_{d=2}^D\Big(\frac{\alpha}{d}\Big)^{k_d}.
\]
On the other hand,
\begin{eqnarray*}
\E\Big[R_{\alpha,\beta}^{k_1}\prod_{d=2}^D(N_{\alpha,\beta,d})_{k_d}\Big] 
&= &\E\Big[R_{\alpha,\beta}^{k_1} \prod_{d=2}^D\E\big[(N_{\alpha,\beta,d})_{k_d} \mid R_{\alpha, \beta} \big]\Big] = 
\E\Big[R_{\alpha,\beta}^{k_1}\prod_{d=2}^D\Big(\frac{\alpha}{d}\Big)^{k_d}R_{\alpha,\beta}^{d k_d}\Big]\\
&= &\E\big[R_{\alpha,\beta}^s\big] \prod_{d=2}^D\Big(\frac{\alpha}{d}\Big)^{k_d} 
= \Big(\frac{\beta}{\beta+s}\Big)^\alpha\prod_{d=2}^D\Big(\frac{\alpha}{d}\Big)^{k_d}.
\end{eqnarray*}
Thus, the mixed moments of $(\frac{|\mathcal I_n|}n,N_{n,2},\ldots, N_{n,D})$ converge to those of the limiting vector $(R_{\alpha,\beta},N_{\alpha,\beta,2},\ldots, N_{\alpha,\beta,D})$. By \eqref{eq:mixed-moments-gamma-1}, $\sup_{n\geq 1}\E[N_{n,d}]<\infty$ for every fixed $d\geq2$; hence, the family $(N_{n,d})_{2\leq d\leq D}$, $n\geq 1$, is tight. Finally, since the limiting vector $(R_{\alpha,\beta},N_{\alpha,\beta,2},\ldots, N_{\alpha,\beta,D})$ has finite exponential moments, the mixed moments determine its law. Thus, \eqref{eq:finite-size-components-gamma-1} follows from the method of moments (see e.g.\ \cite[Section~6.1]{JLR00}).
\end{proof}

\subsection{Tightness}
In this section, we prove that $(\sum_{k\geq 2}|\mathcal C_{n,k}|)_{n\geq 1}$ is tight. Together with Proposition~\ref{prop:finite-size-components-gamma-1}, this implies, in particular, that 
\begin{equation}
    \frac{|\mathcal C_{n,1}|}n\xrightarrow[n\to\infty]{\mathrm d} 1 - R_{\alpha,\beta}. \label{eq:giant_converge}
\end{equation}

\begin{proposition}\label{prop:tightness-gamma-1}
Let $\gamma=1$. Then the family 
\[
\big(\sum_{k\geq 2}|\mathcal C_{n,k}|\big)_{n\geq 1} = \big(n-|\mathcal I_n| - |\mathcal C_{n,1}|\big)_{n\geq 1}
\]
is tight. 
\end{proposition}
\begin{proof}
Fix $\eta>0$. For $\varepsilon>0$, let $\mathcal G_n(\varepsilon)$ be the event that there is a loop in $\mathcal L$ of length at least $\varepsilon n$ and range at least $\delta n$, where $\delta=(1-e^{-\varepsilon})/2$, and all loops in $\mathcal L$ of length at least $\varepsilon n$ intersect pairwise.
By Theorem~\ref{T:PPP_converge}, Lemma~\ref{l:range-m} and Corollary~\ref{cor:large-loops-intersect}, one may choose $\varepsilon>0$ such that, for all sufficiently large $n$, the probability of $\mathcal G_n(\varepsilon)$ is at least $1-\eta$. 

\smallskip

Let 
\[
\mathcal R_n(\varepsilon) = \bigcup_{\ell \in \mathcal L_{\geq \varepsilon n}} \operatorname{Range}(\ell)
\]
be the union of the ranges of the loops from $\mathcal L_{\geq \varepsilon n}$, and define $D_n=[n]\setminus\mathcal{R}_n(\varepsilon)$. 
Since the Poisson processes $\mathcal L_{\geq \varepsilon n}$ and $\mathcal L_{<\varepsilon n}$ are independent, it follows from Lemma~\ref{l:length-loop-in-D} that 
\[
\E\Big[\sum_{\ell\in \mathcal L^{D_n}_{<\varepsilon n}}|\ell|\,\big|\,\mathcal L_{\geq \varepsilon n}\Big]\leq 2\alpha \frac{n}{n-|D_n|}.
\]
In particular, since $\mathcal G_n(\varepsilon)$ is determined by $\mathcal L_{\geq \varepsilon n}$ and $|D_n|\leq(1-\delta)n$ on $\mathcal G_n(\varepsilon)$, the above conditional expectation is at most $2\alpha/\delta$ on $\mathcal G_n(\varepsilon)$. 
Furthermore, on $\mathcal G_n(\varepsilon)$, 
\[
\sum_{k\geq 2}|\mathcal C_{n,k}| \leq \sum_{\ell\in \mathcal L^{D_n}_{<\varepsilon n}}|\ell|.
\]
Thus, by Markov's inequality, for any $K\geq 1$,
\[
\limsup_{n\to\infty}\mathbb P\big[\sum_{k\geq 2}|\mathcal C_{n,k}| > K\big]\leq \limsup_{n\to\infty}\Big(\mathbb P\big[\mathcal G_n(\varepsilon)^c\big] + \mathbb P\big[\mathcal G_n(\varepsilon), \sum_{\ell\in \mathcal L^{D_n}_{<\varepsilon n}}|\ell| > K\big]\Big)\leq \eta + \frac{2\alpha}{\delta K}.
\]
Letting $K\to\infty$ and then $\eta\downarrow0$ proves the tightness of $\sum_{k\geq 2}|\mathcal C_{n,k}|$.
\end{proof}

\subsection{Proof of Theorem~\ref{thm:main-gamma-1}}
By Proposition~\ref{prop:finite-size-components-gamma-1} and \eqref{eq:giant_converge}, for every $D\geq 2$, 
\[
\big(\frac{|\mathcal I_n|}n, \frac{|\mathcal C_{n,1}|}n, (N_{n,d})_{2\leq d\leq D}\big) \xrightarrow[n\to\infty]{\mathrm d}\big(R_{\alpha,\beta}, 1 - R_{\alpha,\beta}, (N_{\alpha,\beta,d})_{2\leq d\leq D}\big).
\]
In particular, since $0<R_{\alpha,\beta}<1$ almost surely, $|\mathcal C_{n,1}|\to\infty$ in probability. 
Furthermore, by Proposition~\ref{prop:tightness-gamma-1}, for every $\eta>0$ there exists $D$ such that 
\[
\inf\limits_{n\geq 1}\P\big[|\mathcal C_{n,2}|\leq D\big]>1 - \eta.
\]
On the event $\{|\mathcal C_{n,1}|>D, |\mathcal C_{n,2}|\leq D\}$ there is a one-to-one correspondence between $(|\mathcal C_{n,k}|)_{k\geq 2}$ and $(N_{n,d})_{2\leq d\leq D}$. Together, these observations imply \eqref{eq:main-gamma-1}.
\qed


\smallskip

\section{Case \texorpdfstring{$1/2<\gamma<1$}{1/2<gamma<1}: Proof of Theorem~\ref{T:mesoscopic_components}}

We first prove that $|\mathcal C_{n,1}|/n^\gamma$ converges weakly to $T_{\alpha,\beta}$, see \eqref{eq:convergence-Cn1-gamma-in-(1/2,1)}. 
Fix $\varepsilon>0$ and let $\mathcal R_n(\varepsilon)$ be the union of the ranges of all loops from $\mathcal L_{\geq \varepsilon n^\gamma}$. By \eqref{eq:difference-length-range-2},
\begin{equation}
\frac{1}{n^\gamma}\Big(|\mathcal R_n(\varepsilon)| - \sum_{\ell\in\mathcal L_{\geq \varepsilon n^\gamma}}|\ell|\Big)\xrightarrow[n\to\infty]{\P}0. \label{eq:range_size_diff}
\end{equation}
Hence, by Theorem~\ref{T:PPP_converge}, 
\begin{equation}\label{eq:large_loop_range}
\frac{|\mathcal{R}_n(\varepsilon)|}{n^\gamma}\xrightarrow[n\to\infty]{\mathrm{d}}T_\varepsilon,
\end{equation}
where $T_\varepsilon =\sum_{i:X_i\geq\varepsilon}X_i$.
Note that $T_\varepsilon\uparrow T_{\alpha,\beta} > 0$ almost surely as $\varepsilon\downarrow0$. 

\smallskip

Let $\mathcal G_{n,1}(\varepsilon)$ be the event that all loops (if any) of length at least $\varepsilon n^\gamma$ pairwise intersect. By Corollary~\ref{cor:large-loops-intersect}, 
$\P[\mathcal G_{n,1}(\varepsilon)] \to 1$. On $\mathcal G_{n,1}(\varepsilon)$, $\mathcal R_n(\varepsilon)$ is connected (or empty), hence 
\[
0 \leq |\mathcal C_{n,1}| - |\mathcal R_n(\varepsilon)| \leq \sum_{\ell\in\mathcal L_{<\varepsilon n^\gamma}}|\ell|.
\]
By Lemma~\ref{l:loop-length-small-large}, $\E\big[\sum_{\ell\in\mathcal L_{<\varepsilon n^\gamma}}|\ell|\big]\leq 2\alpha\varepsilon n^\gamma$. Thus, for any $\eta>0$, 
\begin{eqnarray*}
\P\big[\big||\mathcal C_{n,1}| - |\mathcal R_n(\varepsilon)|\big|>\eta n^\gamma\big]
&\leq &\P[\mathcal G_{n,1}(\varepsilon)^c] + \P\big[\mathcal G_{n,1}(\varepsilon), |\mathcal C_{n,1}| - |\mathcal R_n(\varepsilon)|>\eta n^\gamma\big]\\
&\leq &\P[\mathcal G_{n,1}(\varepsilon)^c] + \P\big[\sum_{\ell\in\mathcal L_{<\varepsilon n^\gamma}}|\ell|>\eta n^\gamma\big]
\leq \P[\mathcal G_{n,1}(\varepsilon)^c] + \frac{2\alpha\varepsilon}{\eta}.
\end{eqnarray*}
Letting first $n\to\infty$, then $\varepsilon\downarrow0$ and finally $\eta\downarrow0$, 
gives 
\begin{equation}\label{eq:convergence-Cn1-gamma-in-(1/2,1)}
\frac{|\mathcal C_{n,1}|}{n^\gamma}\xrightarrow[n\to\infty]{\mathrm{d}}T_{\alpha,\beta}.
\end{equation}

Now, we consider the remaining connected components. 
Fix $\varepsilon>0$ and let $\mathcal C_n(\varepsilon)$ be the union of all connected components that contain loops of length at least $\varepsilon n^\gamma$. 
Let $\mathcal G_{n,2}(\varepsilon)$ be the event that $\mathcal C_n(\varepsilon)\neq\emptyset$. 
By Theorem~\ref{T:PPP_converge} (or the definition of the intensity measure), 
\[
\lim_{\varepsilon\to0}\limsup_{n\to\infty}\P[\mathcal G_{n,2}(\varepsilon)^c] = \lim_{\varepsilon\to0}\limsup_{n\to\infty} \big(1 -\P[\exists \ell \in \mathcal{L}: |\ell| \geq \varepsilon n^{\gamma}]\big)=0. 
\]
On $\mathcal G_{n,1}(\varepsilon) \cap \mathcal G_{n,2}(\varepsilon)$, the set $\mathcal{C}_n(\varepsilon)$ is a single component, and from \eqref{eq:range_size_diff} it follows that $|\mathcal{C}_n(\varepsilon)| \geq \varepsilon n^{\gamma}/2$ with high probability. Thus, if $\mathcal{C}_n(\varepsilon) \neq \mathcal{C}_{n,1}$, then $\sum_{\ell \in \mathcal{L}}|\ell| - |\mathcal{C}_{n,1}| \geq \varepsilon n^{\gamma}/2$ with high probability. However, as both $\sum_{\ell \in \mathcal{L}} |\ell|/n^\gamma$ and $|\mathcal{C}_{n,1}|/n^\gamma$ converge in distribution to $T_{\alpha, \beta}$, it follows that on $\mathcal{G}_{n,2}(\varepsilon)$ it must be $\mathcal C_n(\varepsilon) = \mathcal C_{n,1}$ with high probability. This gives
\[
\lim_{\varepsilon\to0}\limsup_{n\to\infty}\P[\mathcal C_n(\varepsilon) \neq\mathcal C_{n,1}]=0.
\]

Let $\Xi'_{\alpha,\beta}$ be an independent Poisson point process distributed identically to $\Xi_{\alpha,\beta}$, write $X_i'$ for its atoms, and define $S'_\varepsilon = \sum_{i:X'_i < \varepsilon} X'_i$ (which is distributed as $T_{\alpha,\beta}$ conditional on $X_1 < \varepsilon$). Further define $\mathcal A_n = \mathcal C_n(\varepsilon)$ on $\mathcal G_{n,2}(\varepsilon)$ and $\mathcal A_n = \{1,\ldots, \lfloor S'_{\varepsilon} n^\gamma\rfloor \wedge n\}$ otherwise. By \eqref{eq:convergence-Cn1-gamma-in-(1/2,1)}, $|\mathcal A_n|/n^\gamma\xrightarrow[]{\mathrm d}T_{\alpha,\beta}$. 

Conditionally on $\mathcal A_n = A \subseteq [n]$, the loops that avoid $\mathcal A_n$ form a Poisson point process distributed as $\mathcal L^{A^c}_{<\varepsilon n^\gamma}$. Furthermore, if $|A|$ is of order $n^\gamma$, then by Corollary~\ref{cor:loops-avoiding-large-set}, $\mathcal L^{A^c}_{<\varepsilon n^\gamma} = \mathcal L^{A^c}$ with high probability. 
By the Skorohod representation theorem, we may work on a probability space on which $|\mathcal A_n|/n^\gamma \to T_{\alpha,\beta}$ almost surely and the connected components in $\mathcal A_n^c$ are induced by loops from an independent loop soup distributed as $\mathcal L$. 
Thus, by Theorem~\ref{thm:PPP-convergence-avoiding}, 
\begin{equation}\label{eq:convergence-An}
\Big(\frac{|\mathcal A_n|}{n^\gamma}, \sum_{\ell\in \mathcal L:\ell\subseteq \mathcal A_n^c}\delta_{|\ell|/n^{1-\gamma}}, \frac{1}{n^{1-\gamma}}\sum_{\ell\in \mathcal L:\ell\subseteq \mathcal A_n^c}|\ell|\Big)
\xrightarrow[]{\mathrm d}\big(T_{\alpha,\beta}, \Xi_{\alpha,T_{\alpha,\beta}}, \int x\Xi_{\alpha, T_{\alpha,\beta}}(dx)\big).
\end{equation}

By Corollary~\ref{cor:loops-avoiding-large-set}, with high probability, all loops that avoid $\mathcal A_n$ are simple and pairwise disjoint; thus, with high probability, the sizes of connected components formed by the loops avoiding $\mathcal A_n$ are precisely the lengths of the loops that avoid $\mathcal A_n$. Since $\lim_{\varepsilon\to0}\limsup_{n\to\infty}\P[\mathcal A_n\neq\mathcal C_{n,1}]=0$, the joint convergence in \eqref{eq:mesoscopic_components} follows from \eqref{eq:convergence-An}. \qed
\begin{remark}
It follows from the proof that, with high probability, loops avoiding $\mathcal C_{n,1}$ are simple and pairwise disjoint, with the largest having the length of order $n^{1-\gamma}$.
\end{remark}


\smallskip

\section{Case \texorpdfstring{$\gamma=1/2$}{gamma=1/2}: Proof of Theorem~\ref{T:critical_components}}

Let $\mathcal{LL}$ be a Poisson point process on $\N$ with intensity measure $\alpha\mu(\ell:|\ell|=\cdot)$. The Poisson process of loops with intensity $\alpha\mu$ can be sampled by first sampling the loop lengths according to $\mathcal{LL}$ and then sampling the loops from $\Q_m$, for $m\in\mathcal{LL}$, independently. 
By Theorem~\ref{T:PPP_converge}, for any $c>0$, 
\begin{equation}\label{eq:PPP-convergence-1/2}
\sum_{m\in\mathcal{LL}:\,m\geq c\sqrt n}\delta_{m/\sqrt n} \xrightarrow[n\to\infty]{\mathrm{d}}\sum_{i:X_i\geq c}\delta_{X_i}
\end{equation}
in the space of finite measures with the weak topology. (Indeed, almost surely, $X_i\neq c$ for all $i$, and \eqref{eq:longest_loop} rules out points escaping to infinity.) Thus, writing $N_n$ for the total number of loops and $m_1 \geq \ldots \geq m_{N_n}$ for their lengths, we have 
\[
\big(\frac{m_1}{\sqrt n},\ldots, \frac{m_r}{\sqrt n}\big)\xrightarrow[n\to\infty]{\mathrm d}(X_1,\ldots, X_r),
\]
for every $r\geq 1$. By the Skorohod representation theorem, we may couple the loop-length point processes $\mathcal{LL}$ and $\Xi_{\alpha, \beta}$ so that $m_i/\sqrt{n}\to X_i$ almost surely for all $i$. Hence, it suffices to prove \eqref{eq:critical_components} conditionally on such $m_i$'s and $X_i$'s. 

\smallskip

Given the loop lengths $(m_i)_{1\leq i\leq N_n}$, let $(L_i)_{1\leq i\leq N_n}$ be independent loops sampled, respectively, from $(\Q_{m_i})_{1\leq i\leq N_n}$, and let $G_n$ be the random graph on $\N$ with an edge between every $i<j $ whenever $L_i$ and $L_j$ intersect (where we set $L_k = \emptyset$ for $k > N_n$). For each connected component $D$ of $G_n$, let $r_n(D) = |\bigcup_{i\in D}\operatorname{Range}(L_i)|$ be the size of the connected component induced by the loops from $D$ in $[n]$. Note that $(|\mathcal C_{n,k}|)_{k\geq 1}$ is the decreasing ordering of the multiset $\{r_n(D)\}_D$. Further, we define the weight of connected component $D$ as the total length of all the loops in $D$, $w_n(D) = \sum_{i\in D}|L_i|$, and let $W_{n,1}\geq W_{n,2}\geq\ldots$ be the decreasing ordering of the multiset $\{w_n(D)\}_D$ (with $W_{n,k}=0$ if there are fewer than $k$ connected components in $G_n$). 
By \eqref{eq:difference-length-range-2}, the number of vertices of $[n]$ visited at least twice by the loops from $\mathcal L$ is tight. Therefore,
\[
\frac1{\sqrt n}\sum_{k\geq 1}\big(W_{n,k} - |\mathcal C_{n,k}|\big)\xrightarrow[n\to\infty]{\P} 0,
\]
and it suffices to prove \eqref{eq:critical_components} with $|\mathcal C_{n,k}|$ replaced by $W_{n,k}$.

\smallskip

For $r\geq 1$, let $G_n^{(r)}$ be the random graph on $[r]$ with an edge between every $1\leq i<j\leq r$ whenever $L_i$ and $L_j$ intersect, and let $G^{(r)}$ be the random graph on $[r]$ in which an edge $(i,j)$ occurs with probability  $1 - e^{-X_iX_j}$ independently of all other edges. The probability that two loops $L_i$ and $L_j$ of lengths $m_i$ and $m_j$ intersect is at most $m_i m_j/n$. Hence, conditional on $m_1, \ldots, m_{N_n}$, the probability that there is an edge in $G_n$ where one endpoint is larger than $r$ is at most
\[
\frac{1}{n} \big(\sum_{i=1}^{N_n} m_i) \big( \sum_{j > r}^{N_n} m_j).
\]
Taking expectations and using Theorem~\ref{T:PPP_converge} makes this probability arbitrarily small whenever $r$ is chosen large enough. Furthermore, the number of edges of $G$ is finite almost surely, as observed before the statement of Theorem~\ref{T:critical_components}. Thus, for any $\eta\in(0,1)$ there is an $r$ such that, with probability at least $1-\eta$, the connected components of $G_n$ resp.\ $G$ containing vertices from $[r]$ are the same as those of $G_n^{(r)}$ resp.\ $G^{(r)}$. Hence, it suffices to prove that for every $r\geq 1$ and $K\geq 1$, 
\[
\Big(\frac{W_{n,1}^{(r)}}{\sqrt n},\ldots, \frac{W_{n,K}^{(r)}}{\sqrt n}\Big)\xrightarrow[n\to\infty]{\mathrm d}
\Big(W_{\alpha,\beta,1}^{(r)},\ldots, W_{\alpha,\beta,K}^{(r)}\Big),
\]
conditionally on the loop lengths $m_i$'s and $X_i$'s (coupled) such that $m_i/\sqrt n\to X_i$ for all $i$, where $(W_{n,k}^{(r)})_{k\geq 1}$ resp.\ $(W_{\alpha,\beta,k}^{(r)})_{k\geq 1}$ denote the weights of the connected components of $G_n^{(r)}$ resp.\ $G^{(r)}$ in decreasing order. 
This convergence is immediate from Corollary~\ref{cor:intersection-graph}. 
\qed


\smallskip

\section{Case \texorpdfstring{$0<\gamma<1/2$}{0<gamma<1/2}: Proof of Theorem~\ref{T:small_components}}

By Corollary~\ref{cor:loops-gamma<1/2}, with high probability, all loops of $\mathcal L$ are pairwise disjoint and simple. On this event, $(|\mathcal C_{n,k}|)_{k\geq 1}$ is the decreasing ordering of the multiset $\{|\ell|\}_{\ell\in \mathcal L}$. Thus, the desired convergence follows from Theorem~\ref{T:PPP_converge}.
\qed

\subsection*{Statement of AI usage}
The key proof ideas were developed in communication with ChatGPT (version Sol--5.6). The authors improved, streamlined, and reorganized several of the suggested arguments given by the AI. They did the vast majority of the writing and take full responsibility for any mistakes.

\bibliographystyle{alphaurl}
\bibliography{loop_bib}

@article {CS16,
    AUTHOR = {Chang, Yinshan and Sapozhnikov, Artem},
     TITLE = {Phase transition in loop percolation},
   JOURNAL = {Probab. Theory Related Fields},
  FJOURNAL = {Probability Theory and Related Fields},
    VOLUME = {164},
      YEAR = {2016},
    NUMBER = {3-4},
     PAGES = {979--1025},
      ISSN = {0178-8051,1432-2064},
   MRCLASS = {60K35 (60J10)},
  MRNUMBER = {3477785},
       DOI = {10.1007/s00440-015-0624-x},
       URL = {https://doi.org/10.1007/s00440-015-0624-x},
}

@book {LeJan11,
    AUTHOR = {Le Jan, Yves},
     TITLE = {Markov paths, loops and fields},
    SERIES = {Lecture Notes in Mathematics},
    VOLUME = {2026},
      NOTE = {Lectures from the 38th Probability Summer School held in
              Saint-Flour, 2008,
              \'Ecole d'\'Et\'e{} de Probabilit\'es de Saint-Flour.
              [Saint-Flour Probability Summer School]},
 PUBLISHER = {Springer, Heidelberg},
      YEAR = {2011},
     PAGES = {viii+124},
      ISBN = {978-3-642-21215-4},
   MRCLASS = {60J27 (60J45 60K35)},
  MRNUMBER = {2815763},
MRREVIEWER = {Achim\ Klenke},
       DOI = {10.1007/978-3-642-21216-1},
       URL = {https://doi.org/10.1007/978-3-642-21216-1},
}

@article {LJL13,
    AUTHOR = {Le Jan, Yves and Lemaire, Sophie},
     TITLE = {Markovian loop clusters on graphs},
   JOURNAL = {Illinois J. Math.},
  FJOURNAL = {Illinois Journal of Mathematics},
    VOLUME = {57},
      YEAR = {2013},
    NUMBER = {2},
     PAGES = {525--558},
      ISSN = {0019-2082,1945-6581},
   MRCLASS = {60C05 (60G55 60J10 60K35)},
  MRNUMBER = {3263044},
       URL = {http://projecteuclid.org/euclid.ijm/1408453593},
}

@book {Kal17,
    AUTHOR = {Kallenberg, Olav},
     TITLE = {Random measures, theory and applications},
    SERIES = {Probability Theory and Stochastic Modelling},
    VOLUME = {77},
 PUBLISHER = {Springer, Cham},
      YEAR = {2017},
     PAGES = {xiii+694},
      ISBN = {978-3-319-41596-3; 978-3-319-41598-7},
   MRCLASS = {60G55 (60G57 60J68)},
  MRNUMBER = {3642325},
MRREVIEWER = {Frank\ Aurzada},
       DOI = {10.1007/978-3-319-41598-7},
       URL = {https://doi.org/10.1007/978-3-319-41598-7},
}

@article {Cha17,
    AUTHOR = {Chang, Yinshan},
     TITLE = {Supercritical loop percolation on {$\Bbb Z^d$} for {$d\geq
              3$}},
   JOURNAL = {Stochastic Process. Appl.},
  FJOURNAL = {Stochastic Processes and their Applications},
    VOLUME = {127},
      YEAR = {2017},
    NUMBER = {10},
     PAGES = {3159--3186},
      ISSN = {0304-4149,1879-209X},
   MRCLASS = {60K35 (60J10 82B43)},
  MRNUMBER = {3692311},
       DOI = {10.1016/j.spa.2017.02.003},
       URL = {https://doi.org/10.1016/j.spa.2017.02.003},
}

@article {Vog26,
    AUTHOR = {Vogel, Quirin},
     TITLE = {{$1+O(1)$} asymptotics for loop percolation in five and higher
              dimensions},
   JOURNAL = {Int. Math. Res. Not. IMRN},
  FJOURNAL = {International Mathematics Research Notices. IMRN},
      YEAR = {2026},
    volume = {2026},
    NUMBER = {9},
     PAGES = {Paper No. rnag084, 18},
      ISSN = {1073-7928,1687-0247},
   MRCLASS = {82B43},
  MRNUMBER = {5067664},
       DOI = {10.1093/imrn/rnag084},
       URL = {https://doi.org/10.1093/imrn/rnag084},
}

@book {BM08,
    AUTHOR = {Bondy, J. A. and Murty, U. S. R.},
     TITLE = {Graph theory},
    SERIES = {Graduate Texts in Mathematics},
    VOLUME = {244},
 PUBLISHER = {Springer, New York},
      YEAR = {2008},
     PAGES = {xii+651},
      ISBN = {978-1-84628-969-9},
   MRCLASS = {05-01 (05Cxx)},
  MRNUMBER = {2368647},
MRREVIEWER = {Arthur\ M.\ Hobbs},
       DOI = {10.1007/978-1-84628-970-5},
       URL = {https://doi.org/10.1007/978-1-84628-970-5},
}

@article {Cha15,
    AUTHOR = {Chang, Yinshan},
     TITLE = {A convergence result on the lengths of {M}arkovian loops},
   JOURNAL = {Electron. Commun. Probab.},
  FJOURNAL = {Electronic Communications in Probability},
    VOLUME = {20},
      YEAR = {2015},
     PAGES = {no. 73, 11},
      ISSN = {1083-589X},
   MRCLASS = {60J10 (60G55)},
  MRNUMBER = {3417445},
       DOI = {10.1214/ECP.v20-4263},
       URL = {https://doi.org/10.1214/ECP.v20-4263},
}

@misc{LeJan25,
      title={Loop clusters on complete graphs}, 
      author={Le Jan, Yves},
      year={2025},
      eprint={2504.16976},
      archivePrefix={arXiv},
      primaryClass={math.PR},
}

@misc{MS26,
      title={Critical curve of loop percolation on the $d$-regular tree}, 
      author={Makowiec, Luca and Sapozhnikov, Artem},
      year={2026},
      eprint={2606.27520},
      archivePrefix={arXiv},
      primaryClass={math.PR},
}

@book{LP18,
    AUTHOR = {Last, G\"unter and Penrose, Mathew},
     TITLE = {Lectures on the {P}oisson process},
    SERIES = {Institute of Mathematical Statistics Textbooks},
    VOLUME = {7},
 PUBLISHER = {Cambridge University Press, Cambridge},
      YEAR = {2018},
     PAGES = {xx+293},
      ISBN = {978-1-107-45843-7; 978-1-107-08801-6},
   MRCLASS = {60G55 (60D05 60F05 60G57 60H05)},
  MRNUMBER = {3791470},
MRREVIEWER = {Christoph\ Th\"ale},
}

@misc{Vog26new, 
    author = {Vogel, Quirin}, 
    title = {Logarithmic corrections for four-dimensional loop percolation}, 
    year = {2026}, 
    eprint = {2611.06691}, 
    archivePrefix = {arXiv}, 
    primaryClass = {math.PR} 
}

@misc{BDKM26, 
    author = {Betz, Volker and  Drewitz, Alexander and Klippel, Andreas Klippel and Mönch, Christian}, 
    title = {(Non-)coincidence of critical parameters for Poisson Zoos and Loop Soup Percolation on {$\mathbb Z^d$}, {$d>4$}, and {${\mathbb T}_d$}, {$d\geq 3$}}, 
    year = {2026}, 
    eprint = {2608.11198}, 
    archivePrefix = {arXiv}, 
    primaryClass = {math.PR} 
}

@book{JLR00,
    AUTHOR = {Janson, Svante and {\L}uczak, Tomasz and Ruci{\'n}ski, Andrzej},
     TITLE = {Random graphs},
    SERIES = {Wiley-Interscience Series in Discrete Mathematics and
              Optimization},
 PUBLISHER = {Wiley-Interscience, New York},
      YEAR = {2000},
     PAGES = {xii+333},
      ISBN = {0-471-17541-2},
   MRCLASS = {05-02 (05C80 60-02 60C05 60F05 82B41)},
  MRNUMBER = {1782847},
       DOI = {10.1002/9781118032718},
       URL = {https://doi.org/10.1002/9781118032718},
}

@article {Ald97,
    AUTHOR = {Aldous, David},
     TITLE = {Brownian excursions, critical random graphs and the
              multiplicative coalescent},
   JOURNAL = {Ann. Probab.},
  FJOURNAL = {The Annals of Probability},
    VOLUME = {25},
      YEAR = {1997},
    NUMBER = {2},
     PAGES = {812--854},
      ISSN = {0091-1798,2168-894X},
   MRCLASS = {60C05 (60J50)},
  MRNUMBER = {1434128},
MRREVIEWER = {Endre\ Cs\'{a}ki},
       DOI = {10.1214/aop/1024404421},
       URL = {https://doi.org/10.1214/aop/1024404421},
}

\end{document}